\documentclass[11pt]{article}
\usepackage[utf8]{inputenc}
\usepackage[T1]{fontenc}
\usepackage[margin=1in]{geometry}
\usepackage{amsmath,amsthm,amssymb}
\usepackage{booktabs}
\usepackage{array}
\usepackage{tabularx}
\usepackage{xcolor}
\usepackage{tikz}
\usepackage{mathrsfs}
\usepackage{listings}
\usepackage[shortlabels]{enumitem}  
\usepackage{algorithm}
\usepackage{algpseudocode}
\usepackage[colorlinks=true, linkcolor=blue, citecolor=blue, urlcolor=blue, unicode]{hyperref}
\newtheorem{theorem}{Theorem}[section]
\newtheorem{lemma}[theorem]{Lemma}
\newtheorem{corollary}[theorem]{Corollary}

\newtheorem{definition}[theorem]{Definition}

\theoremstyle{remark}

\allowdisplaybreaks

\lstdefinestyle{python}{
	language=Python,
	basicstyle=\ttfamily\small,
	keywordstyle=\color{blue},
	stringstyle=\color{red},
	commentstyle=\color{green!60!black},
	numbers=left,
	numberstyle=\tiny\color{gray},
	stepnumber=1,
	numbersep=5pt,
	backgroundcolor=\color{gray!10},
	showspaces=false,
	showstringspaces=false,
	breaklines=true,
	frame=single
}

\title{Lubell Bounds and the Poset Ramsey Number of
	\texorpdfstring{$(A\subsetneq B)\parallel C$}{(A ⊊ B) ∥ C}}
\author{Yuan Si\\ \texttt{yuan\_si@aliyun.com}}
\date{}

\begin{document}
	\maketitle
	
\begin{abstract}
	Let $n\ge4$. A family $\mathcal{F}\subsetneq2^{[n]}$ is \emph{legal} if
	$\varnothing,[n]\notin\mathcal{F}$ and $\mathcal{F}$ contains no three pairwise
	distinct sets $A,B,C$ with $A\subsetneq B$, $A\parallel C$, $B\parallel C$,
	where $\parallel$ denotes incomparability, that is,
	neither set contains the other. We write
	$(A\subsetneq B)\parallel C$ for this forbidden triple. The Lubell function of
	$\mathcal{F}$ is $\lambda_n(\mathcal{F})=\sum_{X\in\mathcal{F}}\binom{n}{|X|}^{-1}$,
	and we determine its maximum over legal families:
	$\lambda_n(\mathcal{F})\le 1+\binom n2^{-1}$, with equality attained for
	every $n\ge4$.
	As an application of this Lubell bound, we show that the $k$-color
	induced poset Ramsey number of the forbidden triple is
	$R_k\bigl((A\subsetneq B)\parallel C\bigr)=k+2$ for every $k\ge2$.
\end{abstract}
	
	\tableofcontents
	
	\section{Introduction}\label{sec:intro}
	
\subsection{Power sets and layers}
Let $E$ be a finite ground set. Its \emph{power set} is the family of all
subsets of $E$,
\[
2^{E}=\{X:X\subseteq E\},
\]
so that both $\varnothing$ and $E$ itself belong to it. Throughout we take
$E=[n]=\{1,2,\dots,n\}$ for a positive integer $n$; thus $2^{[n]}$ is the
family consisting of $[n]$ and all of its subsets. For example, the power sets for $n\in\{1,2,3,4\}$ are

\begingroup\footnotesize\raggedright
$2^{[1]}=\{\varnothing,\{1\}\}$,\\
$2^{[2]}=\{\varnothing,\{1\},\{2\},\{1,2\}\}$,\\
$2^{[3]}=\{\varnothing,\{1\},\{2\},\{3\},\{1,2\},\{1,3\},\{2,3\},\{1,2,3\}\}$,\\
$2^{[4]}=\{\varnothing,\{1\},\{2\},\{3\},\{4\},\{1,2\},\{1,3\},\{1,4\},\{2,3\},\{2,4\},\{3,4\},\{1,2,3\},\{1,2,4\},\{1,3,4\},\{2,3,4\},\{1,2,3,4\}\}$.
\par\endgroup

The elementary identity $|2^{[n]}|=2^n$ is well known and follows
immediately by induction on $n$, since adjoining one new element to the
ground set doubles the number of subsets. We use it without further proof.

For $0\le i\le n$, a member $X\in2^{[n]}$ with $|X|=i$ is called an
\emph{$i$-element subset} of $[n]$. Grouping the members by their size gives
the \emph{$i$-th layer}
\[
\binom{[n]}{i}=\{X\subseteq[n]:|X|=i\},\qquad 0\le i\le n ,
\]
whose size is $\binom ni$; in particular
$\binom{[n]}{0}=\{\varnothing\}$ and $\binom{[n]}{n}=\{[n]\}$. The layers
are pairwise disjoint, and
\[
2^{[n]}=\bigsqcup_{i=0}^{n}\binom{[n]}{i},
\qquad \sum_{i=0}^{n}\binom ni=2^{n}.
\]

For instance, $2^{[4]}$ splits into the five layers
$\binom{[4]}{0},\binom{[4]}{1},\binom{[4]}{2},\binom{[4]}{3},\binom{[4]}{4}$:
\[
\begin{aligned}
	\binom{[4]}{0}&=\{\varnothing\},\\
	\binom{[4]}{1}&=\{\{1\},\{2\},\{3\},\{4\}\},\\
	\binom{[4]}{2}&=\{\{1,2\},\{1,3\},\{1,4\},\{2,3\},\{2,4\},\{3,4\}\},\\
	\binom{[4]}{3}&=\{\{1,2,3\},\{1,2,4\},\{1,3,4\},\{2,3,4\}\},\\
	\binom{[4]}{4}&=\{\{1,2,3,4\}\},
\end{aligned}
\]
giving $\binom{4}{0}+\binom{4}{1}+\binom{4}{2}+\binom{4}{3}+\binom{4}{4}=1+4+6+4+1=16=2^4$ members in total.

\subsection{Partial order relations and posets}
The relation $\subseteq$ is the \emph{subset} relation: $X\subseteq Y$ means
that every element of $X$ lies in $Y$, equality being allowed. When $X$ is
contained in $Y$ but the two are not equal, we write $X\subsetneq Y$ for a
\emph{proper subset}. Equivalently, $X\subsetneq Y$ means $X\subseteq Y$ and
$X\ne Y$. Since $\subseteq$ will be used throughout, the next definition gives the
standard name and axioms for relations of this kind.
\begin{definition}[Partial orders and incomparability]\label{def:poset}
	A \emph{partial order} on a set is a relation $\preceq$ such that, for all elements
	$x,y,z$ of the underlying set,
	\begin{enumerate}[(i)]
		\item $x\preceq x$ \emph{(reflexivity)};
		\item $x\preceq y$ and $y\preceq x$ imply $x=y$ \emph{(antisymmetry)};
		\item $x\preceq y$ and $y\preceq z$ imply $x\preceq z$ \emph{(transitivity)}.
	\end{enumerate}
	A set equipped with a partial order is a \emph{partially ordered set}, or \emph{poset}.
	Two elements $x,y$ are \emph{incomparable}, written $x\parallel y$, if neither
	$x\preceq y$ nor $y\preceq x$ holds.
\end{definition}

On $2^{[n]}$ the subset relation $\subseteq$ satisfies the three axioms above,
so $2^{[n]}$ ordered by inclusion is a poset; the same holds for every family
$\mathcal{F}\subseteq2^{[n]}$ with the order inherited from $2^{[n]}$. In this
poset, $X\parallel Y$ means exactly that neither $X\subseteq Y$ nor
$Y\subseteq X$ holds, and $X\subsetneq Y$ means $X\subseteq Y$ with $X\ne Y$.
This order records only whether one set contains another; whether two sets
intersect is irrelevant. In particular, $X\parallel Y$ does not mean
$X\cap Y=\varnothing$: in $2^{[3]}$, $\{1,2\}\parallel\{2,3\}$ although
their intersection is $\{2\}$, and $\{1\}\parallel\{2\}$ although they are
disjoint.
	
A poset is a \emph{lattice} if every pair of elements $x,y$ has a least
upper bound $p$ and a greatest lower bound $q$. In symbols, 
\[
\begin{aligned}
	&x\preceq p,\quad y\preceq p,
	&&\text{and}\quad \underbrace{x\preceq z,\ y\preceq z}_{z\ \text{is an arbitrary upper bound of }x,\, y}\ \Longrightarrow\ p\preceq z ;\\[2pt]
	&q\preceq x,\quad q\preceq y,
	&&\text{and}\quad \underbrace{z\preceq x,\ z\preceq y}_{z\ \text{is an arbitrary lower bound of }x,\, y}\ \Longrightarrow\ z\preceq q.
\end{aligned}
\]
Antisymmetry makes $p$ and $q$ unique, so each depends only on the pair
$x,y$. 

A \emph{Boolean lattice} is a lattice with a least element and a greatest
element in which every element has a complement, and in which
\emph{distributivity} holds: greatest lower bounds distribute over least
upper bounds, and conversely. In $2^{[n]}$ ordered by inclusion these four
requirements are supplied by the set operations themselves, as follows:
\[
\begin{aligned}
	&\text{least and greatest elements:}
	&&\varnothing\subseteq X\subseteq[n]\quad (X\in2^{[n]}\ \text{arbitrary}) ;\\
	&\text{least upper and greatest lower bounds:}
	&&A\cup B,\quad A\cap B ;\\
	&\text{complement of }X:
	&&[n]\setminus X,\quad
	X\cap\bigl([n]\setminus X\bigr)=\varnothing,\quad
	X\cup\bigl([n]\setminus X\bigr)=[n] ;\\
	&\text{distributivity:}
	&&A\cap(B\cup C)=(A\cap B)\cup(A\cap C) ;\\
	&&&A\cup(B\cap C)=(A\cup B)\cap(A\cup C).
\end{aligned}
\]
Here $A\cup B$ is the smallest member of $2^{[n]}$ containing both $A$ and
$B$, and $A\cap B$ the largest contained in both; hence the complement line says
that the greatest lower bound of $X$ and $[n]\setminus X$ is $\varnothing$
and their least upper bound is $[n]$. The two distributive identities are
immediate from the elementwise definitions of $\cup$ and $\cap$. Hence
$2^{[n]}$ with $\subseteq$ is a Boolean lattice.

The poset $2^{[n]}$ ordered by $\subseteq$ is also called the
\emph{$n$-dimensional Boolean lattice}. Throughout this paper, every Boolean
lattice mentioned is such a power set, and every partial order is the
inclusion relation on a family of subsets of $[n]$. No other posets and no
other order relations occur. 
	
We now name five small posets, writing all of them in the language of
subsets of $[n]$: elements are subsets, the order is inclusion, and larger
sets are drawn higher, so that $\mathrm{V}$ and $\Lambda$ refer only to the
shape. Here $\mathcal{C}_n$ and $\mathcal{A}_n$ denote a chain and an
antichain on $n$ elements, respectively.
\begin{itemize}
	\item the \emph{chain} $\mathcal{C}_n$: distinct subsets
	$X_1,X_2,\dots,X_n\subseteq[n]$ with
	\[
	X_1\subsetneq X_2\subsetneq\cdots\subsetneq X_n,
	\]
	so every two elements of $\mathcal{C}_n$ are comparable;
	\item the \emph{antichain} $\mathcal{A}_n$: distinct subsets
	$Y_1,Y_2,\dots,Y_n\subseteq[n]$ with
\[
Y_i\parallel Y_j\quad(1\le i<j\le n),
\]
	so every two elements of $\mathcal{A}_n$ are incomparable;
	\item the \emph{$\mathrm{V}$-shape}: three subsets $X,Y,Z$ with
	$X\subsetneq Y$, $X\subsetneq Z$ and $Y\parallel Z$, that is, one subset
	contained in two others;
	\item the \emph{$\Lambda$-shape} (an inverted $\mathrm{V}$): three subsets
	$X,Y,Z$ with $X\subsetneq Z$, $Y\subsetneq Z$ and $X\parallel Y$, that is,
	one subset containing two others;
	\item the \emph{$(A\subsetneq B)\parallel C$ poset}: subsets
	$A\subsetneq B$ and a third subset $C$ with $A\parallel C$ and
	$B\parallel C$; in this paper it is also called the \emph{forbidden
		triple}.
\end{itemize}
We can directly observe (without proof) that the inclusion structure of any
three distinct sets is, up to relabeling, exactly one of the following five
posets: $\mathcal{C}_3$, $\mathcal{A}_3$, the $\mathrm{V}$-shape, the
$\Lambda$-shape, and $(A\subsetneq B)\parallel C$.

\subsection{Lubell function and LYM inequality}
The following weight was introduced by Lubell~\cite{lubell1966} in his short
proof of Sperner's theorem: each member $X\in2^{[n]}$ is assigned the weight
$1/\binom n{|X|}$, and the weight of a family is the sum of the weights of
its members. It is the basic quantity studied in this paper.

\begin{definition}[Lubell function]\label{def:lubell}
	For $\mathcal{F}\subseteq2^{[n]}$, put
	\[
	\lambda_n(\mathcal{F})=\sum_{X\in\mathcal{F}}\frac1{\binom{n}{|X|}} .
	\]
\end{definition}
We shall use the following property repeatedly. If
$\mathcal{F}=\bigsqcup_{i=1}^{k}\mathcal{F}_i$ is a finite disjoint union,
then
$\lambda_n(\mathcal{F})=\sum_{i=1}^{k}\lambda_n(\mathcal{F}_i)$. Indeed,
\begin{equation}\label{eq:additivity}\tag{Additivity}
	\sum_{i=1}^{k}\lambda_n(\mathcal{F}_i)
	=\sum_{i=1}^{k}\sum_{X\in\mathcal{F}_i}\frac1{\binom{n}{|X|}}
	=\sum_{X\in\mathcal{F}}\frac1{\binom{n}{|X|}},
\end{equation}
because each $X\in\mathcal{F}$ lies in exactly one $\mathcal{F}_i$ and each
summand depends only on $X$. This additivity is used whenever $\mathcal{F}$
is split into blocks.
	
\begin{theorem}[LYM inequality~\cite{yamamoto1954,meshalkin1963,bollobas1965,lubell1966}]
	If $\mathcal{F}\subseteq2^{[n]}$ is an antichain, then
	\begin{equation}\label{LYM}\tag{LYM}
		\lambda_n(\mathcal{F})\le1,
	\end{equation}
with equality if and only if
$\mathcal{F}=\binom{[n]}{i}$ for some $0\le i\le n$~\upshape\cite{bey2005}.
\end{theorem}
Forbidding $\mathcal{C}_2$ means exactly that $\mathcal{F}$ is an antichain,
and by \eqref{LYM} the maximum of $\lambda_n(\mathcal{F})$ among families
forbidding $\mathcal{C}_2$ is $1$. We now replace $\mathcal{C}_2$ by the
three-element poset $(A\subsetneq B)\parallel C$ and seek the analogous
bound on $\lambda_n(\mathcal{F})$ when this poset is forbidden in $2^{[n]}$.
The next definition makes this condition precise.
Theorem~\ref{thm:main} below determines the exact maximum of
$\lambda_n(\mathcal F)$ over legal families, of the same shape as \eqref{LYM}.

		\begin{definition}[Legal families]\label{def:legal}
		A family $\mathcal{F}\subsetneq2^{[n]}$ is \emph{legal} if
		\begin{enumerate}[(i)]
			\item $\varnothing\notin\mathcal{F}$ and $[n]\notin\mathcal{F}$;
			\item there are no three subsets $A,B,C\in\mathcal{F}$ with
			$A\subsetneq B$, $A\parallel C$ and $B\parallel C$ (the forbidden triple).
		\end{enumerate}
	\end{definition}
	
	\begin{theorem}[Main theorem]\label{thm:main}
		For every $n\ge4$ and every legal $\mathcal F\subsetneq2^{[n]}$,
		\[
		\lambda_n(\mathcal F)\le 1+\frac{2}{n(n-1)}=1+\binom n2^{-1},
		\]
		and the bound is attained, so the maximum is exactly
		$1+\binom n2^{-1}$.
	\end{theorem}

	One family attaining the bound of the main theorem is the following. Put
	\begin{equation}\tag{Ex-family}\label{eq:extremal-family}
		\mathcal I_n=\bigl\{\{a\}:1\le a\le n-2\bigr\}
		\cup\bigl\{[n-2], [n-1], [n]\setminus\{n-1\}\bigr\},
	\end{equation}
	a family of $n+1$ members, which is not an antichain. By the squeezing criterion \eqref{eq:criterion} the
	family $\mathcal I_n$ is legal, and
	\[
	\lambda_n(\mathcal I_n)=\frac{n-2}{n}+\frac2n+\frac1{\binom n2}
	=1+\frac{2}{n(n-1)} .
	\]

\subsection{Poset Ramsey numbers}
\begin{definition}[$k$-color induced poset Ramsey number]\label{def:ramsey}
	Let $\mathcal P$ be a finite poset. For an integer $k\ge2$ set
	\[
	R_k(\mathcal P)
	=\min\left\{\,n:\ \text{every }\chi:2^{[n]}\to\{1,2,\dots,k\}
	\text{ admits a monochromatic induced copy of }\mathcal P\,\right\},
	\]
	where such a monochromatic induced copy of $\mathcal P$ is a family
	$\left\{X_p:p\in\mathcal P\right\}\subseteq2^{[n]}$ of one color with
	$X_p\subseteq X_q$ if and only if $p\le_{\mathcal P}q$.
\end{definition}

The number $R_k(\mathcal P)$ was introduced by Axenovich and
Walzer~\cite{axenovich2017}; for the forbidden triple
$(A\subsetneq B)\parallel C$ of Definition~\ref{def:legal}(ii), we determine
it exactly.
\begin{theorem}\label{thm:ramsey}
	For every integer $k\ge2$,
	\[
	R_k\bigl((A\subsetneq B)\parallel C\bigr)=k+2 .
	\]
\end{theorem}
	
The exact values for the other four three-element posets are known. For
$\mathcal{C}_3$ and $\mathcal{A}_3$ they come from the layered-coloring
and symmetric-chain-decomposition arguments of~\cite{axenovich2017}, in
the multicolor form recorded in~\cite{chen2024}; those for the
$\mathrm{V}$- and $\Lambda$-shapes are given in~\cite{chen2024}.
\begin{theorem}\label{thm:known-ramsey}
	For every integer $k\ge2$:
	\begin{enumerate}[(i)]
	\item $R_k(\mathcal{C}_3)=2k$~\upshape\cite{axenovich2017,chen2024};
	\item $R_k(\mathcal{A}_3)=\min\bigl\{N:\binom N{\lfloor N/2\rfloor}\ge 2k+1\bigr\}$~\upshape\cite{axenovich2017,chen2024};
	\item $R_k(\mathrm{V}\text{-shape})=k+1$~\upshape\cite{chen2024};
	\item $R_k(\Lambda\text{-shape})=k+1$.
	\end{enumerate}
\end{theorem}
The last two are equal because the order-reversing map
$X\mapsto[n]\setminus X$ on $2^{[n]}$ carries copies of the
$\mathrm{V}$-shape to copies of the $\Lambda$-shape.
Theorem~\ref{thm:ramsey} thus settles the last of the five three-element
posets. The diagonal multicolor Ramsey numbers of the other four are given
in Theorem~\ref{thm:known-ramsey}. The recent multicolor
study~\cite{tan2026} uses the same induced notion of a copy and treats $C_{2,1}\cong(A\subsetneq B)\parallel C$, in their notation, only as an
off-diagonal target.

\subsection{Notation and conventions}
The objects studied here are discrete rather than continuous, and every
parameter below is a count or an index on a finite ground set. Such
parameters are integers, and they are positive except where a definition or
an explicit range allows the value $0$.

For $1\le d\le4$, the maximal values of $\lambda_d$ over legal families are
verified in Appendix~\ref{app:lowdim} by an exhaustive search. Induced
subfamilies inherit legality, since the forbidden triple is an induced
condition. 

If $\mathcal{F}$ is an antichain, \eqref{LYM} gives
$\lambda_n(\mathcal{F})\le1<1+\frac{2}{n(n-1)}$ and the main theorem follows. We
therefore assume below that $\mathcal{F}$ is legal and not an antichain.

We use
\[
S=\{a\in[n]:\{a\}\in\mathcal{F}\},\quad s=|S|,\quad
g_n(u)=\frac un+\frac{n-u}{u+1}\quad(0\le u\le n).
\]
For $0\le u\le n-1$,
\[
g_n(u+1)-g_n(u)=\frac1n-\frac{n+1}{(u+1)(u+2)}\le0,
\]
because $(u+1)(u+2)\le n(n+1)$. Hence $g_n$ is nonincreasing on
$\{0,1,\dots,n\}$.
	
	\section{Preliminaries}\label{sec:prelim}
	\subsection{The equivalent criterion}
	\begin{lemma}[The squeezing criterion]\label{lem:criterion}
		Let $\mathcal{F}\subseteq \left(2^{[n]}\setminus\{\varnothing,[n]\}\right)$ be a non-antichain. Then $\mathcal{F}$ contains no forbidden triple if and only if
		\begin{equation}\tag{$\ast$}\label{eq:criterion}
			\forall\, A\subsetneq B\in\mathcal{F},\quad
			\forall\, C\in\left(\mathcal{F}\setminus\{A,B\}\right):\qquad
			A\subsetneq C\quad\text{or}\quad C\subsetneq B .
		\end{equation}
	\end{lemma}
	\begin{proof}
			We use the standard logical connectives
		\[
		\begin{aligned}
			\neg:\ \text{not},\qquad \wedge:\ \text{and},\qquad \vee:\ \text{or}.
		\end{aligned}
		\]
		Throughout, $A\subsetneq B\in\mathcal{F}$ and
		$C\in\left(\mathcal{F}\setminus\{A,B\}\right)$ are arbitrary; hence $A,B,C$ are
		pairwise distinct and every inclusion among them is strict. Since
		$X\parallel Y\iff X\nsubseteq Y$ and $Y\nsubseteq X$,
		\[
		\neg(X\parallel Y)\iff X\subsetneq Y\ \vee\ Y\subsetneq X\qquad(X\ne Y).
		\]
		
		\emph{($\Rightarrow$).} No forbidden triple in $\mathcal{F}$ forces
		$\neg(A\parallel C\wedge B\parallel C)$, so
		\[
		\begin{aligned}
			\neg(A\parallel C\wedge B\parallel C)
			&\iff \underbrace{C\subsetneq A}_{\substack{C\subsetneq A\subsetneq B\\ \Rightarrow C\subsetneq B}}
			\ \vee\ A\subsetneq C\ \vee\ C\subsetneq B\ \vee\
			\underbrace{B\subsetneq C}_{\substack{A\subsetneq B\subsetneq C\\ \Rightarrow A\subsetneq C}} \Longrightarrow A\subsetneq C\ \vee\ C\subsetneq B ,
		\end{aligned}
		\]
		which is~\eqref{eq:criterion} for the arbitrary $A,B,C$.
		
		\emph{($\Leftarrow$).} Under~\eqref{eq:criterion},
		\[
		\underbrace{A\subsetneq C}_{\Rightarrow\,\neg(A\parallel C)}
		\ \vee\ \underbrace{C\subsetneq B}_{\Rightarrow\,\neg(B\parallel C)}
		\quad\Longrightarrow\quad
		\neg(A\parallel C\wedge B\parallel C)
		\quad\Longrightarrow\quad
		\text{no forbidden triple in }\mathcal{F}.
		\]
	\end{proof}

	\subsection{Beta integrals and summation identities}
	
	The following identities are used below.
	
	\begin{lemma}[Beta integral representation]\label{lem:beta}
		For $0\le k\le n$,
		\[
		\frac{1}{\binom{n}{k}}=(n+1)\int_0^1 x^k(1-x)^{n-k}\,dx .
		\]
	\end{lemma}
	\begin{proof}
	For integers $a,b\ge1$, the Beta integral is
	$B(a,b)=\int_0^1x^{a-1}(1-x)^{b-1}dx$.
	For $b\ge2$, with
	$u=(1-x)^{b-1}$ and $dv=x^{a-1}dx$, so $v=x^a/a$ and $du=-(b-1)(1-x)^{b-2}dx$, integration by parts ($\int_0^1 u\,dv=\bigl[uv\bigr]_0^1-\int_0^1 v\,du$) gives
	\[
	B(a,b)=\underbrace{\left[\frac{x^a}{a}(1-x)^{b-1}\right]_0^1}_{=\,0\ (a\ge1,\ b\ge2)}
	+\frac{b-1}{a}\int_0^1 x^{(a+1)-1}(1-x)^{(b-1)-1}dx
	=\frac{b-1}{a}\,B(a+1,b-1).
	\]
If $k=n$, then $B(n+1,1)=\int_0^1x^n dx=\frac1{n+1}$, so
$(n+1)B(n+1,1)=1=1/\binom nn$ and no iteration is needed.
If $k<n$, then $b=n-k+1\ge2$; taking $a=k+1$ and iterating the recursion
$n-k$ times gives
    \[
	\begin{aligned}
		&(n+1)\int_0^1x^k(1-x)^{n-k}dx
		=(n+1)B(k+1,n-k+1)=(n+1)\frac{n-k}{k+1}\,B(k+2,n-k) \\[2pt]
		&=\cdots=(n+1)\frac{(n-k)!}{(k+1)(k+2)\cdots n}\,B(n+1,1) =(n+1)\frac{(n-k)!}{(k+1)(k+2)\cdots n}\, \int_0^1x^n dx \\[2pt]
		&=(n+1)\frac{(n-k)!}{n!/k!}\cdot\frac1{n+1}
		=\frac{k!\,(n-k)!}{n!}=\frac{1}{\binom{n}{k}} .
	\end{aligned}
	\]
\end{proof}
	
	\begin{lemma}[Summation identities]\label{lem:sums}
		Let $0\le q\le n$. Then
		\begin{align}
			\sum_{k=0}^{q}\frac{\binom{q}{k}}{\binom{n}{k}}&=\frac{n+1}{n+1-q};\tag{Eq-1}\label{eq:sum1}\\
			\sum_{k=2}^{q}\frac{\binom{q}{k}}{\binom{n}{k}}&=\frac{q(q-1)}{n(n+1-q)};\tag{Eq-2}\label{eq:sum2}\\
		\sum_{P\subseteq X\subsetneq[n]}\frac{1}{\binom{n}{|X|}}
		&=\frac{n-p}{p+1}\qquad (P\subsetneq[n],\ |P|=p);\tag{Eq-3}\label{eq:sum3}
		\end{align}
	\end{lemma}
	
	\begin{proof}
		\emph{\eqref{eq:sum1}.} 
		\[
		\begin{aligned}
			&\sum_{k=0}^{q}\frac{\binom{q}{k}}{\binom{n}{k}}
			=\sum_{k=0}^{q}\binom{q}{k}\underbrace{\frac1{\binom{n}{k}}}_{\text{by Lemma}~\ref{lem:beta}} =(n+1)\int_0^1\sum_{k=0}^{q}\binom{q}{k}x^k\underbrace{(1-x)^{n-k}}_{=\,(1-x)^{n-q}(1-x)^{q-k}}\,dx \\[2pt]
			&=(n+1)\int_0^1(1-x)^{n-q}\,
			\underbrace{\sum_{k=0}^{q}\binom{q}{k}x^k(1-x)^{q-k}}
			_{\substack{\text{by binomial theorem}\\ (x+(1-x))^q=1}}\,dx =(n+1)\int_0^1(1-x)^{n-q}\,dx \\[2pt]
			&=(n+1)\left[-\frac{(1-x)^{n-q+1}}{n-q+1}\right]_0^1
			=\frac{n+1}{n+1-q}.
		\end{aligned}
		\]

		\emph{\eqref{eq:sum2}.} In \eqref{eq:sum1} the terms $k=0$ and $k=1$ equal $1$ and $q/n$, respectively; subtracting them gives
		\[
		\sum_{k=2}^{q}\frac{\binom{q}{k}}{\binom{n}{k}}
		=\frac{n+1}{n+1-q}-1-\frac qn
		=\frac{q}{n+1-q}-\frac qn
		=\frac{q(q-1)}{n(n+1-q)} .
		\]
		
\emph{\eqref{eq:sum3}.} Put $Y=[n]\setminus X$; then
$P\subseteq X\subsetneq[n]\iff\varnothing\ne Y\subseteq \left([n]\setminus P\right)$,
and $\binom{n}{|X|}=\binom{n}{|Y|}$. Hence
\[
\begin{aligned}
	\sum_{P\subseteq X\subsetneq[n]}\frac1{\binom{n}{|X|}}
	&=\sum_{\varnothing\ne Y\subseteq \left([n]\setminus P\right)}\frac1{\binom{n}{|Y|}}
	=\sum_{j=1}^{n-p}\frac{\binom{n-p}{j}}{\binom{n}{j}} =\underbrace{\sum_{j=0}^{n-p}\frac{\binom{n-p}{j}}{\binom{n}{j}}}_{\text{by }\eqref{eq:sum1}\ (q=n-p)} 
	-\underbrace{\frac{\binom{n-p}{0}}{\binom{n}{0}}}_{=\,1}\\[2pt]
	&=\frac{n+1}{n+1-(n-p)}-1
	=\frac{n+1}{p+1}-1=\frac{n-p}{p+1}.
\end{aligned}
\]
	\end{proof}
	
	\subsection{Weight comparisons and binomial coefficient estimates}
	\begin{lemma}[The lower ratio is nonincreasing]\label{lem:beta-monotone}
		Let $0\le \omega\le n$ and put
		\[
		\beta_a=\frac{\binom{\omega}{a}}{\binom{n}{a}} \qquad (0\le a\le\omega).
		\]
		Then $\beta_a$ is nonincreasing in $a$;
		in particular
		\[
		\beta_1=\frac{\omega}{n}\ \ (\omega\ge1),\quad
		\beta_2=\frac{\omega(\omega-1)}{n(n-1)}\ \ (\omega\ge2),\quad
		\beta_\omega=\frac{1}{\binom{n}{\omega}},\quad
		\beta_1-\beta_2=\frac{\omega(n-\omega)}{n(n-1)}\ \ (\omega\ge2).
		\]
	\end{lemma}
	\begin{proof}
		To prove that $\beta_a$ is nonincreasing in $a$, it suffices to show
		$\beta_{a+1}/\beta_a\le1$ for $0\le a\le\omega-1$:
		\[
		\frac{\beta_{a+1}}{\beta_a}
		=\frac{\binom{\omega}{a+1}/\binom{n}{a+1}}{\binom{\omega}{a}/\binom{n}{a}}
		=\frac{\binom{\omega}{a+1}}{\binom{\omega}{a}}\cdot\frac{\binom{n}{a}}{\binom{n}{a+1}}
		=\frac{\omega-a}{a+1}\cdot\frac{a+1}{n-a}=\frac{\omega-a}{n-a}\le1 .
		\]
		In particular
		\[
		\beta_1=\frac{\binom{\omega}{1}}{\binom{n}{1}}=\frac{\omega}{n}\ \ (\omega\ge1);\quad
		\beta_2=\frac{\binom{\omega}{2}}{\binom{n}{2}}=\frac{\omega(\omega-1)}{n(n-1)}\ \ (\omega\ge2);\quad
		\beta_\omega=\frac{\binom{\omega}{\omega}}{\binom{n}{\omega}}=\frac1{\binom{n}{\omega}};
		\]
		\[
		\beta_1-\beta_2=\frac{\omega}{n}-\frac{\omega(\omega-1)}{n(n-1)}
		=\frac{\omega(n-1)-\omega(\omega-1)}{n(n-1)}
		=\frac{\omega(n-\omega)}{n(n-1)}\ \ (\omega\ge2).
		\]
	\end{proof}
	
	\begin{lemma}[The upper ratio is nondecreasing]\label{lem:alpha-monotone}
		Let $0\le\omega\le n$ and put
		\[
		\alpha_j=\frac{\binom{n-\omega}{j}}{\binom{n}{\omega+j}}\qquad(0\le j\le n-\omega).
		\]
		Then $\alpha_j$ is nondecreasing in $j$; in particular
		\[
		\alpha_{n-\omega-1}=\frac{n-\omega}{n}\ \ (n-\omega\ge1),\quad
		\alpha_0=\frac1{\binom{n}{\omega}},\quad \alpha_{n-\omega}=1,
		\quad
		\alpha_{n-\omega-2}=\frac{(n-\omega)(n-\omega-1)}{n(n-1)}\ \ (n-\omega\ge2).
		\]
	\end{lemma}
	\begin{proof}
		To prove that $\alpha_j$ is nondecreasing in $j$, it suffices to show
		$\alpha_{j+1}/\alpha_j\ge1$ for $0\le j\le n-\omega-1$:
		\[
		\frac{\alpha_{j+1}}{\alpha_j}
		=\frac{\binom{n-\omega}{j+1}/\binom{n}{\omega+j+1}}{\binom{n-\omega}{j}/\binom{n}{\omega+j}}
		=\frac{\binom{n-\omega}{j+1}}{\binom{n-\omega}{j}}\cdot \frac{\binom{n}{\omega+j}}{\binom{n}{\omega+j+1}}
		=\frac{n-\omega-j}{j+1}\cdot\frac{\omega+j+1}{n-\omega-j}
		=\frac{\omega+j+1}{j+1}\ge1 .
		\]
		In particular
		\[
		\alpha_{n-\omega-1}=\frac{\binom{n-\omega}{n-\omega-1}}{\binom{n}{n-1}}=\frac{n-\omega}{n}\quad(n-\omega\ge1);\quad
		\alpha_0=\frac{\binom{n-\omega}{0}}{\binom{n}{\omega}}=\frac1{\binom{n}{\omega}};\quad
		\alpha_{n-\omega}=\frac{\binom{n-\omega}{n-\omega}}{\binom{n}{n}}=1;
		\]
		\[
		\alpha_{n-\omega-2}=\frac{\binom{n-\omega}{n-\omega-2}}{\binom{n}{n-2}}
		=\frac{\binom{n-\omega}{2}}{\binom{n}{2}}=\frac{(n-\omega)(n-\omega-1)}{n(n-1)}\quad(n-\omega\ge2).
		\]
	\end{proof}
	
	\begin{lemma}[Basic estimates for binomial coefficients]\label{lem:binom-est}
		For $n\ge4$:
		\begin{enumerate}[(i)]
			\item if $1\le j\le n-1$, then $\displaystyle \frac1{\binom{n}{j}}\le\frac1n$;
			\item if $2\le j\le n-2$, then $\displaystyle \frac1{\binom{n}{j}}\le\frac{2}{n(n-1)}$;
			\item if $3\le j\le n-3$, then $\displaystyle \frac1{\binom{n}{j}}\le\frac{6}{n(n-1)(n-2)}$.
		\end{enumerate}
	\end{lemma}
\begin{proof}
	Put $r=\min\{j,n-j\}$ (empty products are $1$); then
	$r\le\lfloor n/2\rfloor$ and
	\[
	\frac1{\binom{n}{j}}
	=\underbrace{\frac1{\binom{n}{r}}}_{\binom{n}{j}=\binom{n}{n-j}}
	=\underbrace{\frac{r!}{n(n-1)\cdots(n-r+1)}}_{\binom{n}{r}=\frac{n!}{r!(n-r)!}}
	=\prod_{k=1}^{r}\underbrace{\frac{k}{n-k+1}}_{\substack{< 1\\[1pt] (2k\le2r\le2\lfloor n/2\rfloor< n+1)}} .
	\]
	\emph{(i)} $1\le j\le n-1\Rightarrow r\ge1$:
	\[
	\frac1{\binom{n}{j}}=\underbrace{\frac1n}_{k=1}\cdot
	\underbrace{\prod_{k=2}^{r}\frac{k}{n-k+1}}_{\le1}\le\frac1n .
	\]
	\emph{(ii)} $2\le j\le n-2\Rightarrow r\ge2$:
	\[
	\frac1{\binom{n}{j}}=\underbrace{\frac1n\cdot\frac2{n-1}}_{=\frac2{n(n-1)}}\cdot
	\underbrace{\prod_{k=3}^{r}\frac{k}{n-k+1}}_{\le1}\le\frac2{n(n-1)} .
	\]
	\emph{(iii)} $3\le j\le n-3\Rightarrow r\ge3$ (vacuous for $n\in\{4,5\}$):
	\[
	\frac1{\binom{n}{j}}
	=\underbrace{\frac1n\cdot\frac2{n-1}\cdot\frac3{n-2}}_{=\frac6{n(n-1)(n-2)}}\cdot
	\underbrace{\prod_{k=4}^{r}\frac{k}{n-k+1}}_{\le1}\le\frac6{n(n-1)(n-2)} .
	\]
\end{proof}
	 
	\section{Structural Lemmas}\label{sec:structure}
	For the decomposition below we need the minimal and maximal members of $\mathcal{F}$.
	Write
	\[
	\mathrm{Min}(\mathcal{F})=\left\{\,E\in\mathcal{F}:\ \nexists\,X\in\mathcal{F}\ \text{with}\ X\subsetneq E\,\right\},\quad
	\mathrm{Max}(\mathcal{F})=\left\{\,M\in\mathcal{F}:\ \nexists\,X\in\mathcal{F}\ \text{with}\ M\subsetneq X\,\right\}.
	\]
	Since $\mathcal{F}$ is finite and, being non-antichain, nonempty, $\mathrm{Min}(\mathcal{F})$ and $\mathrm{Max}(\mathcal{F})$ are nonempty
	and each is an antichain by definition. The lemma fixes one $M\in\mathrm{Max}(\mathcal{F})$.
	
\begin{lemma}[Maximal-element decomposition]\label{lem:maxdecomp}
	Let $\mathcal{F}\subsetneq2^{[n]}$ be legal and not an antichain, and let
	$M\in\mathrm{Max}(\mathcal{F})$. Then
	\begin{enumerate}[(i)]
		\item for every $M'\in\left(\mathcal{F}\setminus 2^M\right)$ we have $M\parallel M'$;
		\item $\mathcal{F}\setminus 2^M$ is an antichain;
		\item for every $A\in(\mathcal{F}\cap 2^M)\setminus\{M\}$ and every
		$M'\in\left(\mathcal{F}\setminus 2^M\right)$, we have $A\subsetneq M'$.
	\end{enumerate}
\end{lemma}
\begin{proof}
	\emph{(i)} Let $M'\in\left(\mathcal F\setminus2^M\right)$, so $M'\in\mathcal F$ and $M'\not\subseteq M$. Then
	\[
	M\subseteq M'\ \overset{M\in\mathrm{Max}(\mathcal F)}{\Longrightarrow}\ M'=M
	\ \Longrightarrow\ M'\subseteq M\quad(\text{contradicting }M'\not\subseteq M),
	\]
	hence $M\not\subseteq M'$ and
	\[
	M\parallel M'\iff M\not\subseteq M'\ \wedge\ M'\not\subseteq M .
	\]
	
	\emph{(ii)} Suppose $M'_1\subsetneq M'_2$ in $\mathcal F\setminus2^M$. Then
	\[
	\begin{aligned}
		&\underbrace{M'_i\not\subseteq M,\ M\subseteq M}_{M'_i\ne M\ (i=1,2)},\quad
		\underbrace{M'_1\subsetneq M'_2}_{M'_1\ne M'_2}
		\ \Longrightarrow\ M'_1,M'_2,M\ \text{pairwise distinct};\\[2pt]
		&\underbrace{M'_1\parallel M,\ M'_2\parallel M}_{\text{by (i)}}\ \Longrightarrow\
		(M'_1,M'_2,M)\ \text{is a forbidden triple}\quad(\text{contradicting legality}).
	\end{aligned}
	\]
	Hence no such pair exists, i.e.\ $\mathcal F\setminus2^M$ is an antichain.
	
	\emph{(iii)} Let $A\in(\mathcal F\cap2^M)\setminus\{M\}$ and $M'\in\left(\mathcal F\setminus2^M\right)$. Then
	\[
	\begin{aligned}
		&\underbrace{A\subseteq M,\ A\ne M}_{\Rightarrow\,A\subsetneq M},\qquad
		\underbrace{M'\not\subseteq M,\ M\subseteq M}_{\Rightarrow\,M'\ne M},\qquad
		\underbrace{A\subseteq M,\ M'\not\subseteq M}_{\Rightarrow\,M'\ne A} \\[2pt]
		&\Longrightarrow\quad A\subsetneq M,\quad A,M',M\ \text{pairwise distinct}.
	\end{aligned}
	\]
	Applying~\eqref{eq:criterion} to $A\subsetneq M$ with third set $M'$ gives
	\[
	A\subsetneq M'\ \vee\ M'\subsetneq M,\qquad
	M'\subsetneq M\Longrightarrow M'\subseteq M\quad(\text{contradicting }M'\not\subseteq M),
	\]
	hence $A\subsetneq M'$.
\end{proof}
	
\begin{corollary}\label{cor:lower-nonempty}
	Let $\mathcal{F}\subsetneq2^{[n]}$ be legal and not an antichain. Then
	$(\mathcal{F}\cap2^M)\setminus\{M\}\ne\varnothing$ for every $M\in\mathrm{Max}(\mathcal{F})$.
\end{corollary}
\begin{proof}
	For $M\in\mathrm{Max}(\mathcal F)$, $M\in\left(\mathcal F\cap2^M\right)$; suppose
	$(\mathcal F\cap2^M)\setminus\{M\}=\varnothing$. Then
	\[
	(\mathcal F\cap2^M)\setminus\{M\}=\varnothing
	\iff\mathcal F\cap2^M=\{M\}
	\Longrightarrow\mathcal F=\{M\}\sqcup(\mathcal F\setminus2^M).
	\]
	\[
	\begin{aligned}
		&\mathcal F=\{M\}\sqcup(\mathcal F\setminus2^M)\ \wedge\
		\underbrace{M\parallel M'}_{\substack{\forall M'\in\left(\mathcal F\setminus2^M\right)\\ \text{by Lemma~\ref{lem:maxdecomp}(i)}}}\ \wedge
		\underbrace{M'\parallel M''}_{\substack{\forall M'\ne M''\in\left(\mathcal F\setminus2^M\right)\\  \text{by Lemma~\ref{lem:maxdecomp}(ii)}}}\\[2pt]
		&\Longrightarrow\ \mathcal F\ \text{is an antichain}\quad(\text{contradicting ``not an antichain''}).
	\end{aligned}
	\]
	This contradiction proves $(\mathcal F\cap2^M)\setminus\{M\}\ne\varnothing$.
\end{proof}
	
\begin{corollary}\label{cor:min-in-max}
	Let $\mathcal{F}\subsetneq2^{[n]}$ be legal and not an antichain. Then $E\subsetneq M$ for
	every $E\in\mathrm{Min}(\mathcal{F})$ and $M\in\mathrm{Max}(\mathcal{F})$.
\end{corollary}
\begin{proof}
	Let $M\in\mathrm{Max}(\mathcal F)$ and $E\in\mathrm{Min}(\mathcal F)$.
	By Corollary~\ref{cor:lower-nonempty} pick
	$A_0\in(\mathcal F\cap2^M)\setminus\{M\}$; then
	\[
	\begin{aligned}
		&A_0\in(\mathcal F\cap2^M)\setminus\{M\}
		\Longrightarrow A_0\subseteq M,\ A_0\ne M
		\Longrightarrow A_0\subsetneq M,\\[2pt]
		&E=M\Longrightarrow A_0\subsetneq E,\quad A_0\in\mathcal F
		\quad(\text{contradicting }E\in\mathrm{Min}(\mathcal F)).
	\end{aligned}
	\]
	Hence $E\ne M$.
	
	Suppose $E\not\subseteq M$; then $E\in\left(\mathcal F\setminus2^M\right)$.
	By Corollary~\ref{cor:lower-nonempty} pick $A\in(\mathcal F\cap2^M)\setminus\{M\}$;
	Lemma~\ref{lem:maxdecomp}(iii) with $M'=E$ gives
	\[
	A\in\mathcal F,\quad A\subsetneq E
	\quad(\text{contradicting }E\in\mathrm{Min}(\mathcal F)).
	\]
	This contradiction proves $E\subseteq M$; with $E\ne M$ it gives $E\subsetneq M$.
\end{proof}
	
\begin{corollary}\label{cor:S-in-Omega}
	Let $\mathcal{F}\subsetneq2^{[n]}$ be legal and not an antichain, $M\in\mathrm{Max}(\mathcal{F})$,
	and put
	\[
	\Omega=\bigcup_{A\in(\mathcal{F}\cap2^M)\setminus\{M\}}A,\qquad \omega=|\Omega|.
	\]
	Then every singleton of $\mathcal{F}$ lies in $(\mathcal{F}\cap2^M)\setminus\{M\}$; hence
	$S\subseteq\Omega$ and $s\le\omega$.
\end{corollary}
\begin{proof}
	For $\{a\}\in\mathcal F$,
	\[
	\begin{aligned}
		&\underbrace{\{a\}\in\mathrm{Min}(\mathcal F)}
		_{\substack{X\subsetneq\{a\}\Rightarrow X=\varnothing\notin\mathcal F\\ \text{by Definition~\ref{def:legal}(i)}}}
		\ \overset{\text{Corollary~\ref{cor:min-in-max}}}{\Longrightarrow}
		\{a\}\subsetneq M
		\ \Longrightarrow\ \{a\}\in\mathcal F\cap2^M,\ \{a\}\ne M \\[2pt]
		&\Longrightarrow\ \{a\}\in(\mathcal F\cap2^M)\setminus\{M\}
		\ \Longrightarrow\ \underbrace{a\in\Omega}_{a\in\{a\}\subseteq\Omega} .
	\end{aligned}
	\]
	Hence
	\[
	S=\{a\in[n]:\{a\}\in\mathcal F\}\subseteq\Omega,\qquad
	s=|S|\le|\Omega|=\omega .
	\]
\end{proof}
	
	\section{The Singleton-Count Bound}\label{sec:singleton-count}
	\begin{theorem}[A bound in terms of $s$]\label{thm:global}
		Let $\mathcal{F}\subsetneq2^{[n]}$ be legal and not an antichain, $n\ge4$. Then
		\[
		\lambda_n(\mathcal{F})\le \frac sn+\frac{n-s}{s+1}=g_n(s).
		\]
	\end{theorem}
	\begin{proof}
		Recall $S,s$, and $g_n(u)$ from Section~\ref{sec:intro}. We prove $\lambda_n(\mathcal F)\le g_n(s)$ in two cases.
		
		\textbf{Case 1: $s=0$.} Then $\mathcal{F}$ contains no singleton; together with
	$\varnothing,[n]\notin\mathcal{F}$ from Definition~\ref{def:legal}(i) this gives
	$\mathcal{F}\subseteq\bigcup_{k=2}^{n-1}\binom{[n]}{k}$, hence
	\[
	\lambda_n(\mathcal{F})\le\sum_{k=2}^{n-1}1=n-2<n=g_n(0).
	\]
		
		\textbf{Case 2: $s\ge1$.} First we prove a basic fact: If $C\in \mathcal{F}$, $|C| \ge 2$ and $C\cap S \ne \varnothing$, then $S\subseteq C$.
		\[
		\begin{aligned}
			&C\in\mathcal F,\ |C|\ge2,\ x\in C\cap S,\ y\in \left(S\setminus\{x\}\right)
			\quad(\text{$s=1$ trivial})\\[2pt]
			&\Longrightarrow\ \underbrace{\{x\}\subsetneq C,\ \{x\},C,\{y\}\ \text{pairwise distinct}}_{|C|\ge2,\ x\ne y} \\[2pt]
			&\overset{\text{by~\eqref{eq:criterion}}}{\Longrightarrow}\ \underbrace{\{x\}\subsetneq\{y\}}_{\text{fails}}\ \vee\ \{y\}\subsetneq C
			\ \Longrightarrow\ \{y\}\subsetneq C\ \Longrightarrow\ y\in C .
		\end{aligned}
		\]
		Define
		\[
		\begin{aligned}
			&\mathscr A=\{\{x\}:x\in S\},\quad
			\mathscr B=\{B\in\mathcal F:|B|\ge2,\ S\subseteq B\},\quad
			\mathscr C=\{C\in\mathcal F:|C|\ge2,\ C\cap S=\varnothing\} \\[2pt]
			&\Longrightarrow\ \mathcal F=\mathscr A\cup\mathscr B\cup\mathscr C,\quad
			\mathscr A\cap\mathscr B=\mathscr A\cap\mathscr C=\mathscr B\cap\mathscr C=\varnothing \Longrightarrow\ \mathcal F=\mathscr A\sqcup\mathscr B\sqcup\mathscr C .
		\end{aligned}
		\]
		Assume $\mathscr B=\varnothing$, then
		\[
		\begin{aligned}
			&\mathscr B=\varnothing\ \Longrightarrow\ \mathcal F=\mathscr A\sqcup\mathscr C,\quad
			\underbrace{\{x\}\parallel C\quad(\forall x\in S,\ C\in\mathscr C)}_{x\notin C,\ |C|\ge2} \\[2pt]
			&\Longrightarrow\ \bigl(C_1\subsetneq C_2\ \text{in }\mathscr C,\ x\in S\bigr)
			\Longrightarrow\underbrace{(C_1,C_2,\{x\})}_{\substack{\text{pairwise distinct}\\ \{x\}\parallel C_1,\ \{x\}\parallel C_2}}
			\ \text{is a forbidden triple}\quad(\text{contradicting legality}) \\[2pt]
			&\Longrightarrow\ \mathscr C\ \text{is an antichain}\ \Longrightarrow\ \mathcal F\ \text{is an antichain}
			\quad(\text{contradicting ``not an antichain''}).
		\end{aligned}
		\]
		Hence $\mathscr B\ne\varnothing$, and
		\[
		\begin{aligned}
			&P=\bigcap_{B\in\mathscr B}B,\quad Q=P\cap([n]\setminus S),\quad q=|Q| \\[2pt]
			&\Longrightarrow\ \underbrace{S\subseteq P,\ P=S\sqcup Q,\ |P|=s+q}_{\forall B\in\mathscr B:\ S\subseteq B},\quad
			\underbrace{\exists\,y_0\in\left([n]\setminus S\right):\ y_0\notin P}_{B\ne[n]\ (\text{Definition~\ref{def:legal}(i)}),\ P\subseteq B} \\[2pt]
			&\Longrightarrow\ Q\subsetneq \left([n]\setminus S\right)\ \Longrightarrow\ 0\le q\le n-s-1 .
		\end{aligned}
		\]
		\[
		\begin{aligned}
			&C\in\mathscr C,\ B\in\mathscr B,\ x\in S
			\ \Longrightarrow\ \underbrace{\{x\}\subsetneq B,\ \{x\}\not\subseteq C,\ \{x\},B,C\ \text{pairwise distinct}}_{|B|\ge2,\ C\cap S=\varnothing,\ S\subseteq B,\ S\ne\varnothing} \\[2pt]
			&\overset{\text{by~\eqref{eq:criterion}}}{\Longrightarrow}\ \underbrace{\{x\}\subsetneq C}_{\text{fails}}\ \vee\ C\subsetneq B
			\ \Longrightarrow\ C\subsetneq B\quad(\forall B\in\mathscr B) \\[2pt]
			&\Longrightarrow\ C\subseteq\underbrace{\bigcap_{B\in\mathscr B}B}_{=P},\quad
			\underbrace{C\subseteq \left([n]\setminus S\right)}_{C\cap S=\varnothing}
			\ \Longrightarrow\ C\subseteq P\cap([n]\setminus S)=Q .
		\end{aligned}
		\]
		Hence $\mathscr C\subseteq2^Q$. By additivity of $\lambda_n(\mathcal{F})$ over disjoint blocks,
		\begin{align*}
			\lambda_n(\mathcal{F})
			&=\lambda_n(\mathscr{A})+\lambda_n(\mathscr{B})+\lambda_n(\mathscr{C})   \le \frac{s}{n} +\underbrace{\sum_{P\subseteq X\subsetneq[n]}\frac1{\binom{n}{|X|}}}_{\mathscr B\subseteq\{X:P\subseteq X\subsetneq[n]\}}
			+\underbrace{\sum_{k=2}^{q}\frac{\binom{q}{k}}{\binom{n}{k}}}_{\substack{\mathscr C\subseteq2^Q \\  |Q|=q}}                                       \\[2pt]
			&=\frac{s}{n}+\frac{n-s-q}{s+q+1}+\frac{q(q-1)}{n(n+1-q)}
			\quad\bigl(\text{\eqref{eq:sum3} with }|P|=s+q,\ \text{\eqref{eq:sum2}}\bigr)               \\[2pt]
			&\le\frac{s}{n}+\frac{n-s-q}{s+q+1}
			+\frac{q(q-1)(n-q)}{(n+1-q)(s+1)(s+q+1)}
			\quad\bigl((s+1)(s+q+1)\le n(n-q)\bigr)                                              \\[2pt]
			&\le\frac{s}{n}+\frac{n-s-q}{s+q+1}
			+\frac{q(n+1)(n+1-q)}{(n+1-q)(s+1)(s+q+1)}                                           \\[2pt]
			&=\frac{s}{n}+\frac{(n-s-q)(s+1)+q(n+1)}{(s+1)(s+q+1)}   =\frac{s}{n}+\frac{n-s}{s+1}=g_n(s).
		\end{align*}
	\end{proof}
	
	\section{The Maximal-Element Coupling Bound}\label{sec:coupling-bound}
	
\begin{definition}[Low-dimensional input]\label{def:lowdim}
	For $1\le d\le4$ the low-dimensional maxima, verified in Appendix~\ref{app:lowdim} by an exhaustive search, are
	\[
	\max_{\text{legal }\mathcal{F}\subsetneq2^{[d]}}\lambda_d(\mathcal{F})
	=\begin{cases}
		0, & d=1,\\
		1, & d\in \{2,3\},\\
		1+\dfrac{2}{d(d-1)}, & d=4,
	\end{cases}
	\]
	For $2\le d\le4$, the displayed maxima give
	\[
	\lambda_d(\mathcal F)\le1+\frac{2\cdot\mathbf{1}_{d\ge4}}{d(d-1)}
	\quad\text{for every legal }\mathcal F\subsetneq2^{[d]} .
	\]
\end{definition}

	\begin{definition}[Maximal-element parameters]\label{def:params}
		Let $\mathcal{F}\subsetneq2^{[n]}$ be legal and not an antichain, and fix
		$M\in\mathrm{Max}(\mathcal{F})$. Put
		\[
		m=|M|,\qquad
		\Omega=\bigcup_{A\in(\mathcal F\cap2^M)\setminus\{M\}}A,\qquad
		\omega=|\Omega|,\qquad
		s=\bigl|\{\,a\in[n]:\{a\}\in\mathcal{F}\,\}\bigr| .
		\]
		Then $\Omega\subseteq M$, $\left|M\setminus\Omega\right|=m-\omega$, $|[n]\setminus M|=n-m$, and
		Corollaries~\ref{cor:lower-nonempty} and~\ref{cor:S-in-Omega} together with $M\ne[n]$ give
		\[
		1\le\omega\le m\le n-1,\qquad 0\le s\le\omega,\qquad n-m\ge1 .
		\]
	\end{definition}
	
	\begin{lemma}[Structure of $\mathcal{F}\setminus2^M$]\label{lem:upper-structure}
		Under Definition~\ref{def:params}:
		\begin{enumerate}[(i)]
			\item for every $M'\in\left(\mathcal{F}\setminus2^M\right)$ we have $\Omega\subsetneq M'$,
			$M'\cap\left([n]\setminus M\right)\ne\varnothing$, and
			$\left(M\setminus\Omega\right)\not\subseteq M'$;
			\item $\mathcal{F}\setminus2^M$ is an antichain;
			\item put $\Phi(X)=X\setminus\Omega$ and relabel $[n]\setminus\Omega$ as $[n-\omega]$; then
			\[
			\begin{aligned}
				&\varnothing,[n-\omega]\notin\Phi\left(\mathcal{F}\setminus2^M\right),\\[2pt]
				&\Phi\left(\mathcal{F}\setminus2^M\right)
				=\left\{\,M'\setminus\Omega:M'\in\left(\mathcal{F}\setminus2^M\right)\,\right\}
				\subsetneq2^{[n-\omega]},\\[2pt]
				&\left(M'_1\setminus\Omega\right)\parallel \left(M'_2\setminus\Omega\right)
				\qquad\bigl(\forall\,M'_1\ne M'_2\in\left(\mathcal{F}\setminus2^M\right)\bigr);
			\end{aligned}
			\]
			\item on the layer $|M'|=n-1$ $\bigl(|M'\setminus\Omega|=n-\omega-1\bigr)$,
			\[
			\ell_{n-\omega-1}:=\sum_{\substack{M'\in\left(\mathcal{F}\setminus2^M\right)\\ |M'|=n-1}}
			\frac1{\binom{n-\omega}{n-\omega-1}}\le\frac{m-\omega}{n-\omega}.
			\]
		\end{enumerate}
	\end{lemma}
	\begin{proof}
\emph{(i)} First, we prove that $\Omega\subsetneq M'$. For $M'\in\left(\mathcal F\setminus2^M\right)$,
\[
\Omega=\bigcup_{A\in(\mathcal F\cap2^M)\setminus\{M\}}A,\quad
\underbrace{\forall A\in(\mathcal F\cap2^M)\setminus\{M\}:\ A\subsetneq M'}
_{\text{by Lemma~\ref{lem:maxdecomp}(iii)}}
\ \Longrightarrow\ \Omega\subseteq M' .
\]
Since $A\subseteq M$ for every $A\in\left(\mathcal F\cap2^M\right)\setminus\{M\}$, their union satisfies $\Omega\subseteq M$. If $\Omega=M'$, then $M'=\Omega\subseteq M$, contradicting $M'\in\left(\mathcal F\setminus2^M\right)$. Thus $\Omega\subsetneq M'$.

Next, we prove that $M'\cap\left([n]\setminus M\right)\ne\varnothing$.
\[
M'\in\left(\mathcal F\setminus2^M\right)\iff M'\not\subseteq M
\ \Longrightarrow\ M'\cap\left([n]\setminus M\right)\ne\varnothing .
\]

Finally, we prove that $\left(M\setminus\Omega\right)\not\subseteq M'$.
\[
M=\Omega\sqcup\left(M\setminus\Omega\right),\ \Omega\subsetneq M'
\Longrightarrow\ \left(M\setminus\Omega\right)\not\subseteq M' .
\]
Otherwise,
\[
M=\Omega\cup\left(M\setminus\Omega\right)\subseteq M',
\]
contradicting $M\not\subseteq M'$ (Lemma~\ref{lem:maxdecomp}(i)).
		
		\emph{(ii)} $\mathcal F\setminus2^M$ is an antichain by Lemma~\ref{lem:maxdecomp}(ii).
		
		\emph{(iii)} 
	First, we prove that $\varnothing,[n-\omega]\notin\Phi\left(\mathcal{F}\setminus2^M\right)$. By (i), $\Omega\subsetneq M'$ for all $M'\in\left(\mathcal F\setminus2^M\right)$.
	\[
	\varnothing\in\Phi\left(\mathcal{F}\setminus2^M\right)
	\iff \underbrace{\Phi(M')=\varnothing}_{\exists M'\in \left(\mathcal F\setminus2^M\right)}\iff M'=\Omega \quad\overset{\Omega\subseteq M}{\Longrightarrow}\ \underbrace{M'\cap\left([n]\setminus M\right)=\varnothing.}_{\text{contradicting }(i)}
	\]
	\[
	[n-\omega]\in\Phi\left(\mathcal{F}\setminus2^M\right)
	\iff\underbrace{\Phi(M')=[n-\omega]}_{\exists M'\in \left(\mathcal F\setminus2^M\right)}\iff\left(M'\setminus\Omega\right)=\left([n]\setminus\Omega\right)\iff \underbrace{M'=[n].}_{\substack{\text{contradicting}\\  \text{Definition~\ref{def:legal}(i)}}}
	\]
		
		Next, we prove that $\Phi\left(\mathcal{F}\setminus2^M\right)
		=\left\{\,M'\setminus\Omega:M'\in\left(\mathcal{F}\setminus2^M\right)\,\right\}
		\subsetneq2^{[n-\omega]}$.
		\[
		\begin{aligned}
			&\underbrace{\Omega\subsetneq M'\subsetneq[n]}_{\substack{\forall M'\in\left(\mathcal F\setminus2^M\right)\\ \text{ by }(i) \text{ and Definition~\ref{def:legal}}(i)}}
			\ \Longrightarrow\ M'=\Omega\sqcup\left(M'\setminus\Omega\right),\\[2pt]
			&\Phi(M')=\left(M'\setminus\Omega\right) 
			\subsetneq \underbrace{\left([n]\setminus\Omega\right)}_{\overset{\text{relabel}}{=}\ [n-\omega]}
			\Longrightarrow\ \underbrace{\Phi\left(\mathcal F\setminus2^M\right)
				=\left\{\,M'\setminus\Omega:M'\in\left(\mathcal F\setminus2^M\right)\,\right\}}
			_{\text{by image definition and $\varnothing,[n-\omega]\notin\Phi\left(\mathcal{F}\setminus2^M\right)$}}
			\subsetneq2^{[n-\omega]} .
		\end{aligned}
		\]

	Finally, we prove that $\left(M'_1\setminus\Omega\right)\parallel
	\left(M'_2\setminus\Omega\right)$.
\[
\begin{aligned}
	&M'_1\ne M'_2\in\left(\mathcal F\setminus2^M\right),\quad
	M'_i=\Omega\sqcup\left(M'_i\setminus\Omega\right)\ (i=1,2) \\[2pt]
	&\Longrightarrow\
	\Bigl(\left(M'_1\setminus\Omega\right)\subseteq\left(M'_2\setminus\Omega\right)
	\iff M'_1\subseteq M'_2\Bigr),\quad
	\Bigl(\left(M'_2\setminus\Omega\right)\subseteq\left(M'_1\setminus\Omega\right)
	\iff M'_2\subseteq M'_1\Bigr) \\[2pt]
	&\overset{(ii)}{\Longrightarrow}\
	\left(M'_1\setminus\Omega\right)\parallel
	\left(M'_2\setminus\Omega\right).
\end{aligned}
\]
	
		\emph{(iv)}
		\[
		M'\in\left(\mathcal F\setminus2^M\right),\ |M'|=n-1
		\iff M'=[n]\setminus\{x\},\ x\in[n].
		\]
		\[
		\left(M\setminus\Omega\right)\not\subseteq M'\ \overset{\text{(i)}}{\Longrightarrow}\
		\exists\,z\in\left(M\setminus\Omega\right):\ z\notin M'
		\ \Longrightarrow\ \underbrace{z=x}_{M'=[n]\setminus\{x\}}
		\ \Longrightarrow\ x\in \left(M\setminus\Omega\right) .
		\]
		\[
		\bigl|\{\,M'\in\left(\mathcal F\setminus2^M\right):|M'|=n-1\,\}\bigr|
		\le\ \left|\{x: x\in \left(M\setminus\Omega\right)\}\right|=m-\omega,\quad
		\binom{n-\omega}{n-\omega-1}=n-\omega ,
		\]
		\[
		\ell_{n-\omega-1}
		=\frac{\bigl|\{\,M'\in\left(\mathcal F\setminus2^M\right):|M'|=n-1\,\}\bigr|}{n-\omega}
		\le\frac{m-\omega}{n-\omega}.
		\]
	\end{proof}

\begin{theorem}[Maximal-element coupling bound]\label{thm:coupling-bound}
	Let $n\ge4$, let $\mathcal{F}\subsetneq2^{[n]}$ be legal and not an antichain, with
	parameters as in Definition~\ref{def:params}. Assume that, for $4\le d\le n-1$, every legal
	$\mathcal H\subsetneq2^{[d]}$ satisfies
	\begin{equation}\label{eq:induction}\tag{Ieq-assumption}
		\lambda_d(\mathcal H)\le1+\frac{2}{d(d-1)}.
	\end{equation}
	Then $\lambda_n(\mathcal{F})\le f_n(\omega,m,s)$, where
	\begin{equation}\label{eq:f-omega1}\tag{Eq-fn1}
		f_n(1,m,s)=\frac1n+\frac{1}{\binom{n}{n-m}}+\frac{m-1}{n}
		+\mathbf{1}_{n-m\ge2}\,\frac{(n-2)(n-m)}{n(n-1)} ,
	\end{equation}
	and for $\omega\ge2$
	\begin{equation}\label{eq:f-omega2}\tag{Eq-fn2}
		\begin{aligned}
			f_n(\omega,m,s)
			=&\ \frac{\omega(\omega-1)+2\cdot\mathbf{1}_{\omega\ge4}\mathbf{1}_{s\le\omega-2}}{n(n-1)}
			+\frac{s(n-\omega)}{n(n-1)}
			+\frac{\mathbf{1}_{\omega<m}}{\binom{n}{\omega}}\\[2pt]
			& +\frac{1}{\binom{n}{n-m}}+\frac{m-\omega}{n}
			+\mathbf{1}_{n-m\ge2}\,\frac{(n-\omega-1)(n-m)}{n(n-1)} .
		\end{aligned}
	\end{equation}
\end{theorem}
	\begin{proof}
		Write
		\[
		\mathcal{F}
		=\left(\left(\mathcal{F}\cap2^M\right)\setminus\{M\}\right)\ \sqcup\ \{M\}\ \sqcup\ \left(\mathcal{F}\setminus2^M\right),
		\qquad
		\left(\mathcal{F}\cap2^M\right)\setminus\{M\}\subseteq2^\Omega
		\]
		($\Omega$ is the union of the members of $\left(\mathcal{F}\cap2^M\right)\setminus\{M\}$). By additivity of $\lambda_n(\mathcal{F})$,
		\[
		\lambda_n(\mathcal{F})
		=\lambda_n\left(\left(\mathcal{F}\cap2^M\right)\setminus\{M\}\right)
		+\frac1{\binom{n}{m}}
		+\lambda_n\left(\mathcal{F}\setminus2^M\right).
		\]
		
	\textbf{First block $\left(\mathcal{F}\cap2^M\right)\setminus\{M\}$.}
		
    \emph{Case $\omega=1$.} Then $|\Omega|=1$. For every
    $A\in\left(\mathcal F\cap2^M\right)\setminus\{M\}$,
    \[
    A\subseteq\Omega,\quad \underbrace{A\ne\varnothing}_{\text{by Definition~\ref{def:legal}(i)}}
    \quad\Longrightarrow\quad A=\Omega .
    \]
    
    Since $\Omega\ne\varnothing$ is the union of the members of
    $\left(\mathcal F\cap2^M\right)\setminus\{M\}$ (the empty union is $\varnothing$),
    \[
    \left(\mathcal F\cap2^M\right)\setminus\{M\}\ne\varnothing;
    \]
    therefore
    \[
    \left(\mathcal F\cap2^M\right)\setminus\{M\}=\{\Omega\},\qquad
    \lambda_n\left(\left(\mathcal F\cap2^M\right)\setminus\{M\}\right)
    =\frac1{\binom n{|\Omega|}}=\frac1n .
    \]
		
	\emph{Case $\omega=2$.} Then $|\Omega|=2$. For every
	$A\in\left(\mathcal F\cap2^M\right)\setminus\{M\}$,
	\[
	A\subseteq\Omega,\quad \underbrace{A\ne\varnothing}_{\text{by Definition~\ref{def:legal}(i)}}
	\quad\Longrightarrow\quad |A|\in\{1,2\}.
	\]
	Relabel $\Omega$ as $[2]$. By Corollary~\ref{cor:S-in-Omega},
	the $s$ singletons of $\mathcal F$ all lie in
	$\left(\mathcal F\cap2^M\right)\setminus\{M\}$; the only remaining
	possible member is $\Omega$ itself. Moreover
	\[
	m=2\ \Longrightarrow\ \underbrace{\Omega=M}_{\Omega\subseteq M,\ |\Omega|=|M|}
	\ \Longrightarrow\ \Omega\notin\left(\mathcal F\cap2^M\right)\setminus\{M\}.
	\]
	The contrapositive of the preceding display says that
	$\Omega\in\left(\mathcal F\cap2^M\right)\setminus\{M\}$ forces
	$m\ne2$; since $2=\omega\le m$, this gives $2<m$.
	We therefore have
	\[
	\bigl|\{A\in\left(\mathcal F\cap2^M\right)\setminus\{M\}:|A|=2\}\bigr|
	=\mathbf {1}_{\Omega\in\left(\mathcal F\cap2^M\right)\setminus\{M\}}
	\le\mathbf {1}_{2<m},
	\]
	while Corollary~\ref{cor:S-in-Omega} gives
	\[
	\bigl|\{A\in\left(\mathcal F\cap2^M\right)\setminus\{M\}:|A|=1\}\bigr|=s .
	\]
	Grouping the members by size in the definition of $\lambda_n$,
	\[
	\begin{aligned}
		&\lambda_n\left(\left(\mathcal F\cap2^M\right)\setminus\{M\}\right)
		=\sum_{A\in\left(\mathcal F\cap2^M\right)\setminus\{M\}}\frac1{\binom n{|A|}}\\[2pt]
		&=\underbrace{\frac{\bigl|\{A\in\left(\mathcal F\cap2^M\right)\setminus\{M\}:|A|=1\}\bigr|}{\binom n1}}_{=\,s/n}
		+\underbrace{\frac{\bigl|\{A\in\left(\mathcal F\cap2^M\right)\setminus\{M\}:|A|=2\}\bigr|}{\binom n2}}_{\le\,\mathbf {1}_{2<m}/\binom n2}\le\frac sn+\frac{\mathbf {1}_{2<m}}{\binom n2}.
	\end{aligned}
	\]
	Since $0\le s\le2$ by Definition~\ref{def:params},
	\[
	\frac sn\le\frac sn+\underbrace{\frac{2}{n(n-1)}\Bigl(1-\frac s2\Bigr)}_{\ge0}
	=\frac{2}{n(n-1)}+\frac{s(n-2)}{n(n-1)},
	\]
	and therefore
	\[
	\lambda_n\left(\left(\mathcal F\cap2^M\right)\setminus\{M\}\right)
	\le\frac{2}{n(n-1)}+\frac{s(n-2)}{n(n-1)}
	+\frac{\mathbf{1}_{2<m}}{\binom n2},
	\]
	the first three terms of \eqref{eq:f-omega2} at $\omega=2$, where $\mathbf{1}_{\omega\ge4}=0$.
		
		\emph{Case $\omega\ge3$.} For $A\in\left(\mathcal F\cap2^M\right)\setminus\{M\}$,
		\[
		A\subseteq\Omega=\bigcup_{C\in\left(\mathcal F\cap2^M\right)\setminus\{M\}}C,\quad
		\underbrace{A\ne\varnothing}_{\text{by Definition~\ref{def:legal}(i)}}
		\quad\Longrightarrow\quad 1\le|A|\le\omega .
		\]
		
		Relabel $\Omega$ as $[\omega]$ and put
		\[
		d_a=\sum_{\substack{A\in\left(\mathcal{F}\cap2^M\right)\setminus\{M\}\\ |A|=a}}
		\frac1{\binom{\omega}{a}}\qquad(1\le a\le\omega).
		\]
		
		For the top layer,
		\[
		A\in\left(\mathcal F\cap2^M\right)\setminus\{M\},\quad |A|=\omega
		\ \overset{\Omega=\bigcup_{C\in\left(\mathcal F\cap2^M\right)\setminus\{M\}}C}{\Longrightarrow}\
		A\subseteq\Omega,\quad |A|=|\Omega|
		\ \Longrightarrow\ A=\Omega .
		\]
		Hence
		\[
		d_\omega
		=\frac{\bigl|\{A\in\left(\mathcal F\cap2^M\right)\setminus\{M\}:|A|=\omega\}\bigr|}
		{\binom{\omega}{\omega}}
		=\bigl|\{A\in\left(\mathcal F\cap2^M\right)\setminus\{M\}:A=\Omega\}\bigr|
		=\mathbf {1}_{\Omega\in\left(\mathcal F\cap2^M \right)\setminus\{M\}}
		\le1 .
		\]
		
The top-layer computation above shows that the only member of
$\left(\mathcal F\cap2^M\right)\setminus\{M\}$ of size $\omega$ is $\Omega$
itself, so $\mathbf 1_{\Omega\in\left(\mathcal F\cap2^M\right)\setminus\{M\}}$
records exactly whether $\Omega$ belongs to that family. Remove $\Omega$
from $\left(\mathcal F\cap2^M\right)\setminus\{M\}$ in the case
$\Omega\in\left(\mathcal F\cap2^M\right)\setminus\{M\}$. In either case
the remaining family is
$\left(\mathcal F\cap2^M\right)\setminus\{M,\Omega\}$, which is a legal
family in $2^{[\omega]}$, since $\varnothing$ is excluded by
Definition~\ref{def:legal}(i), $[\omega]=\Omega$ is not a member of this
family, and legality is inherited from $\mathcal F$. Its members have
sizes $1,2,\dots,\omega-1$, so
\[
\sum_{a=1}^{\omega-1}d_a
=\sum_{a=1}^{\omega-1}\frac{\bigl|\{A\in\left(\mathcal F\cap2^M\right)\setminus\{M,\Omega\}:|A|=a\}\bigr|}{\binom\omega a}
=\lambda_\omega\left(\left(\mathcal F\cap2^M\right)\setminus\{M,\Omega\}\right).
\]

		Since every $A\in \left(\mathcal F\cap2^M\right)\setminus\{M\}$ satisfies $A\subsetneq M$,
	\[
	\Omega=\bigcup_{C\in\left(\mathcal F\cap2^M\right)\setminus\{M\}}C\subseteq M
	\ \Longrightarrow\ \omega\le m,
	\]
	and
	\[
	\omega=m
	\ \Longrightarrow\ \underbrace{\Omega=M}_{\Omega\subseteq M,\ |\Omega|=|M|}
	\ \Longrightarrow\ \Omega\notin \left(\mathcal F\cap2^M\right)\setminus\{M\}
	\ \Longrightarrow\ d_\omega=0 .
	\]
	Hence
	\[
	d_\omega\le
	\begin{cases}
		1,&\omega<m,\\
		0,&\omega=m,
	\end{cases}
	=\mathbf {1}_{\omega<m}.
	\]
		
	We bound $\lambda_\omega(\mathcal G)$, where $\mathcal G$ denotes
	$\left(\mathcal F\cap2^M\right)\setminus\{M,\Omega\}$ relabeled as a
	family in $2^{[\omega]}$. By Corollary~\ref{cor:S-in-Omega},
	$S\subseteq\Omega$ and every singleton of $\mathcal F$ lies in
	$\left(\mathcal F\cap2^M\right)\setminus\{M\}$; relabel $S$ as a
	subset of $[\omega]$, again denoted $S$. Since $\omega\ge3$, the set
	$\Omega$ is not a singleton, so deleting it removes no singleton;
	the relabeling is a bijection carrying singletons to singletons.
	Hence
	\[
	|S|=s,\qquad
	\bigl\{\{a\}:a\in S\bigr\}
	=\bigl\{A\in\left(\mathcal F\cap2^M\right)\setminus\{M,\Omega\}:|A|=1\bigr\}.
	\]
	We prove
	\[
	\lambda_\omega(\mathcal G)\le1+\frac{2\cdot\mathbf{1}_{\omega\ge4}\mathbf{1}_{s\le\omega-2}}{\omega(\omega-1)} ,
	\]
	whose right-hand side is at least $1$.
	
	\textbf{(i) $\mathcal G$ is an antichain.} Then \eqref{LYM} gives
	$\lambda_\omega(\mathcal G)\le1$, which is the assertion since the
	right-hand side is at least $1$.
	Assume henceforth that $\mathcal G$ is not an antichain, so that \eqref{eq:criterion} applies.
	
	\textbf{(ii) $\omega=3$.} Definition~\ref{def:lowdim} gives
	$\lambda_3(\mathcal G)\le1$, and the right-hand side equals $1$ since
	$\mathbf{1}_{\omega\ge4}=0$.
	
	\textbf{(iii) $\omega\ge4$ and $s\in\{\omega-1,\omega\}$.} Here
	$s\ge3$ and $\mathbf{1}_{s\le\omega-2}=0$. The basic fact from the
	proof of Theorem~\ref{thm:global}, read on $[\omega]$, is
	\[
	\begin{aligned}
		&C\in\mathcal G,\ |C|\ge2,\ x\in C\cap S,\ y\in \left(S\setminus\{x\}\right),\quad
		S=\{a\in[\omega]:\{a\}\in\mathcal G\},\ |S|=s\ge3 \\[2pt]
		&\Longrightarrow\ \underbrace{\{x\}\subsetneq C,\ \{x\},C,\{y\}\ \text{pairwise distinct}}_{|C|\ge2,\ x\ne y}
		\ \overset{\text{by~\eqref{eq:criterion}}}{\Longrightarrow}\
		\underbrace{\{x\}\subsetneq\{y\}}_{\text{fails}}\ \vee\ \{y\}\subsetneq C \\[2pt]
		&\Longrightarrow\ y\in C\ \Longrightarrow\ S\subseteq C .
	\end{aligned}
	\]
	We have $|[\omega]\setminus S|=\omega-s\le1$, so the complement of $S$
	contains at most one element. Hence every non-singleton member of
	$\mathcal G$ meets $S$, and Definition~\ref{def:legal}(i) excludes
	$[\omega]$ itself:
	\[
	\begin{aligned}
		&C\in\mathcal G,\ |C|\ge2\ \overset{\text{basic fact}}{\Longrightarrow}\  \underbrace{S\subseteq C\subsetneq[\omega]}_{C\ne[\omega]\ \text{by Definition~\ref{def:legal}(i)}} \\[2pt]
		&\Longrightarrow\ \underbrace{\text{no such }C\text{ and }\mathcal G\text{ is an antichain}}_{\substack{s=\omega\\ \mathcal G=\left\{\{a\}:a\in[\omega]\right\} \\\text{excluded by (i)}}}\quad\text{or}\quad
		\underbrace{C=S\text{ and }|C|=|S|=\omega-1 }_{s=\omega-1} \\[2pt]
		&\Longrightarrow\ \lambda_\omega(\mathcal G)
		=\underbrace{\frac s\omega}_{s=\omega-1}+\frac{1}{\binom{\omega}{\omega-1}}=1 .
	\end{aligned}
	\]
	
	\textbf{(iv) $\omega\ge4$ and $s\le\omega-2$.} Here
	$\mathbf{1}_{\omega\ge4}=\mathbf{1}_{s\le\omega-2}=1$, and
	\eqref{eq:induction} gives
	\[
	\lambda_\omega(\mathcal G)\le1+\frac{2}{\omega(\omega-1)}
	=1+\frac{2\cdot\mathbf{1}_{\omega\ge4}\mathbf{1}_{s\le\omega-2}}{\omega(\omega-1)} .
	\]
	
	Hence in all four cases
	\[
	\sum_{a=1}^{\omega-1}d_a
	=\lambda_\omega\left(\left(\mathcal F\cap2^M\right)\setminus\{M,\Omega\}\right)
	=\lambda_\omega(\mathcal G)
	\le1+\frac{2\cdot\mathbf{1}_{\omega\ge4}\mathbf{1}_{s\le\omega-2}}{\omega(\omega-1)} .
	\]
	
	By the definition of $\lambda_n$ and of $d_a$
	$\bigl(d_a=\bigl|\{A\in \left(\mathcal F\cap2^M\right)\setminus\{M\}:|A|=a\}\bigr|\big/\binom\omega a\bigr)$,
	\[
	\begin{aligned}
		&\lambda_n\bigl( \left(\mathcal F\cap2^M\right)\setminus\{M\}\bigr)
		=\sum_{A\in\left(\mathcal F\cap2^M\right)\setminus\{M\}}\frac1{\binom n{|A|}} =
		\underbrace{\sum_{a=1}^{\omega}
			\frac{\bigl|\{A\in \left(\mathcal F\cap2^M\right)\setminus\{M\}:|A|=a\}\bigr|}{\binom n a} }_{\text{group by }|A|=a, \, 1\le a\le \omega}\\[2pt]
		&=\sum_{a=1}^{\omega}
		\underbrace{\frac{\binom\omega a}{\binom n a}}_{=\beta_a}
		\underbrace{\frac{\bigl|\{A\in\left(\mathcal F\cap2^M\right)\setminus\{M\}:|A|=a\}\bigr|}{\binom\omega a}}_{=d_a}=\sum_{a=1}^{\omega}\beta_a d_a =\beta_1 d_1+\sum_{a=2}^{\omega-1}\beta_a d_a+\beta_\omega d_\omega \\[2pt]
		&\le\beta_1d_1
		+\underbrace{\beta_2\sum_{a=2}^{\omega-1}d_a}_{\substack{\text{by Lemma~\ref{lem:beta-monotone}}\\ \beta_a\le\beta_2,\ d_a\ge0}}
		+\underbrace{\beta_\omega\mathbf {1}_{\omega<m}}_{d_\omega\le\mathbf {1}_{\omega<m}} \le\beta_1d_1+\underbrace{\beta_2\Bigl(1+\frac{2\cdot\mathbf{1}_{\omega\ge4}\mathbf{1}_{s\le\omega-2}}{\omega(\omega-1)}-d_1\Bigr)}_{\sum_{a=1}^{\omega-1}d_a\le1+\frac{2\cdot\mathbf{1}_{\omega\ge4}\mathbf{1}_{s\le\omega-2}}{\omega(\omega-1)}, \, d_1=\frac s\omega}
		+\beta_\omega\mathbf {1}_{\omega<m} \\[2pt]
		&=\underbrace{\beta_2\Bigl(1+\frac{2\cdot\mathbf{1}_{\omega\ge4}\mathbf{1}_{s\le\omega-2}}{\omega(\omega-1)}\Bigr)}_{\beta_2=\frac{\omega(\omega-1)}{n(n-1)}}
		+\underbrace{(\beta_1-\beta_2)\frac{s}{\omega}}_{\beta_1-\beta_2=\frac{\omega(n-\omega)}{n(n-1)}}
		+\underbrace{\beta_\omega\mathbf {1}_{\omega<m}}_{\beta_\omega=\frac1{\binom{n}{\omega}}}\\[2pt] &=\frac{\omega(\omega-1)+2\cdot\mathbf{1}_{\omega\ge4}\mathbf{1}_{s\le\omega-2}}{n(n-1)}
		+\frac{s(n-\omega)}{n(n-1)}
		+\frac{\mathbf {1}_{\omega<m}}{\binom{n}{\omega}} .
	\end{aligned}
	\]

	\textbf{Second block $\{M\}$.} This contributes $\frac1{\binom{n}{n-m}}=\frac1{\binom{n}{m}}$.
		
	\textbf{Third block $\mathcal{F}\setminus2^M$.}
	
	\emph{Case $n-m=1$.} Since $\omega\le m$, we have $n-\omega\ge n-m=1$;
	we distinguish two subcases.
	
	\emph{Subcase $n-\omega=1$.} Then $n-\omega=n-m=1$, so $\omega=m=n-1$ and
	\[
	\underbrace{\Omega=M}_{\Omega\subseteq M,\ |\Omega|=|M|},
	\qquad\frac{m-\omega}{n}=0 .
	\]
	Lemma~\ref{lem:upper-structure}(i) requires
	$\left(M\setminus\Omega\right)\not\subseteq M'$ for every
	$M'\in\left(\mathcal F\setminus2^M\right)$; but
	$M\setminus\Omega=\varnothing$ is contained in every set, so no such
	$M'$ exists and
	\[
	\mathcal F\setminus2^M=\varnothing,\qquad
	\lambda_n\bigl(\mathcal F\setminus2^M\bigr)=0=\frac{m-\omega}{n}.
	\]
	
	\emph{Subcase $n-\omega\ge2$.} Write $[n]\setminus M=\{z\}$; since
	$\Omega\subseteq M$, we have $z\notin\Omega$.
		By Lemma~\ref{lem:upper-structure}(i), every $M'\in\left(\mathcal{F}\setminus2^M\right)$
	meets $[n]\setminus M$, hence $z\in M'$ and therefore $z\in Y$ for every
	$Y\in\Phi\left(\mathcal{F}\setminus2^M\right)$. By Lemma~\ref{lem:upper-structure}(iii),
	$\Phi\left(\mathcal{F}\setminus2^M\right)$ is an antichain and
	$[n-\omega]\notin\Phi\left(\mathcal{F}\setminus2^M\right)$. Put
	\[
	\Psi=\left\{\,Y\setminus\{z\}:Y\in\Phi\left(\mathcal{F}\setminus2^M\right)\,\right\}
	\subseteq2^{[n-\omega-1]} ,
	\]
	relabeling $[n-\omega]\setminus\{z\}$ as $[n-\omega-1]$; removing the common
	element $z$ preserves incomparability, and
	$Y\ne[n-\omega]$ forces $Y\setminus\{z\}\ne[n-\omega-1]$, so $\Psi$ is an
	antichain avoiding the top layer.
	
	For $0\le k\le n-\omega-2$ put
	\[
	\ell'_k=\frac{\bigl|\{X\in\Psi:|X|=k\}\bigr|}{\binom{n-\omega-1}{k}},
	\qquad
	\gamma_k=\frac{\binom{n-\omega-1}{k}}{\binom n{\omega+1+k}} ,
	\]
	so that~\eqref{LYM} gives
	\[
	\sum_{k=0}^{n-\omega-2}\ell'_k
	=\sum_{k=0}^{n-\omega-2}\sum_{\substack{X\in\Psi\\ |X|=k}}\frac1{\binom{n-\omega-1}{|X|}}
	=\underbrace{\sum_{X\in\Psi}\frac1{\binom{n-\omega-1}{|X|}}}_{\text{group by }|X|=k}
	\ \underbrace{\le1}_{\eqref{LYM}}.
	\]
	
	Each $M'\in\left(\mathcal F\setminus2^M\right)$ has the form
	\[
	M'=\Omega\sqcup\{z\}\sqcup X,\qquad
	X=(M'\setminus\Omega)\setminus\{z\}\in\Psi ,
	\]
	and $M'\mapsto X$ is a bijection, since $\Omega\subsetneq M'$ by
	Lemma~\ref{lem:upper-structure}(i) and $z\in \left(M'\setminus\Omega\right)$; in
	particular $|M'|=\omega+1+|X|$. Since $\Psi$ avoids the top layer of
	$2^{[n-\omega-1]}$, $0\le|X|\le n-\omega-2$. Hence, grouping by
	$k=|X|=|M'|-\omega-1$,
	\[
	\begin{aligned}
		\lambda_n\bigl(\mathcal F\setminus2^M\bigr)
		&=\underbrace{\sum_{M'\in\left(\mathcal F\setminus2^M\right)}\frac1{\binom n{|M'|}}}_{\text{definition}}
		=\underbrace{\sum_{k=0}^{n-\omega-2}\ \sum_{\substack{X\in\Psi\\ |X|=k}}
			\frac1{\binom n{\omega+1+k}}}
		_{\substack{\text{bijection above}\\ |M'|=\omega+1+k}} \\[2pt]
		&=\sum_{k=0}^{n-\omega-2}
		\frac{\bigl|\{X\in\Psi:|X|=k\}\bigr|}{\binom n{\omega+1+k}}
		=\sum_{k=0}^{n-\omega-2}
		\underbrace{\frac{\binom{n-\omega-1}{k}}{\binom n{\omega+1+k}}}_{=\gamma_k}
		\underbrace{\frac{\bigl|\{X\in\Psi:|X|=k\}\bigr|}{\binom{n-\omega-1}{k}}}_{=\ell'_k}
		=\sum_{k=0}^{n-\omega-2}\gamma_k\ell'_k .
	\end{aligned}
	\]
	
	With $\alpha_j=\binom{n-\omega}{j}/\binom n{\omega+j}$ as in Lemma~\ref{lem:alpha-monotone},
	\[
	\gamma_k=\frac{k+1}{n-\omega}\,\alpha_{k+1},
	\qquad\text{hence}\qquad
	\frac{\gamma_{k+1}}{\gamma_k}
	=\frac{k+2}{k+1}\cdot\frac{\alpha_{k+2}}{\alpha_{k+1}}>1 ,
	\]
	because $\alpha_j$ is nondecreasing. Thus $\gamma_k$ is increasing and with $\sum_{k=0}^{n-\omega-2}\ell'_k\le1$ we get
	\[
	\lambda_n\left(\mathcal{F}\setminus2^M\right)
	=\sum_{k=0}^{n-\omega-2}\gamma_k\ell'_k
	\le\gamma_{n-\omega-2}\sum_{k=0}^{n-\omega-2}\ell'_k
	\le\gamma_{n-\omega-2}
	=\frac{\binom{n-\omega-1}{n-\omega-2}}{\binom n{n-1}}
	=\frac{n-\omega-1}{n}=\frac{m-\omega}{n}.
	\]
	
	Thus in both subcases
	\[
	\lambda_n\left(\mathcal F\setminus2^M\right)\le\frac{m-\omega}{n},
	\]
	which is exactly the third-block contribution in \eqref{eq:f-omega1} and
	\eqref{eq:f-omega2}, since $\mathbf{1}_{n-m\ge2}=0$. Hence assume $n-m\ge2$; as $\omega\le m$, we then have
	$n-\omega\ge n-m\ge2$.
	
	\emph{Case $n-m\ge2$ and $n-\omega=2$.} Since $n-\omega\ge n-m\ge2$, this forces
	\[
	n-m=2,\qquad m=\omega=n-2,\qquad
	\underbrace{\Omega=M}_{\Omega\subseteq M,\ |\Omega|=|M|}.
	\]
	Lemma~\ref{lem:upper-structure}(i) requires
	$\left(M\setminus\Omega\right)\not\subseteq M'$ for every
	$M'\in\left(\mathcal F\setminus2^M\right)$; but
	$M\setminus\Omega=\varnothing$ is contained in every set, so no such
	$M'$ exists and
	\[
	\mathcal F\setminus2^M=\varnothing,\qquad
	\lambda_n\bigl(\mathcal F\setminus2^M\bigr)=0 .
	\]
	Since $\omega=n-2\ge2$, \eqref{eq:f-omega2} applies, and
	$\mathbf{1}_{n-m\ge2}=1$; its third-block contribution is
	\[
	\frac{m-\omega}{n}+\frac{(n-\omega-1)(n-m)}{n(n-1)}
	=\underbrace{0}_{m=\omega}
	+\underbrace{\frac{(2-1)\cdot2}{n(n-1)}}_{n-\omega=2,\ n-m=2}
	=\frac{2}{n(n-1)} .
	\]
	Hence
	\[
	\lambda_n\bigl(\mathcal F\setminus2^M\bigr)=0<\frac{2}{n(n-1)} 
	=\frac{m-\omega}{n}+\frac{(n-\omega-1)(n-m)}{n(n-1)},
	\]
	which gives the bound required by \eqref{eq:f-omega2} in this case.
	
	\emph{Case $n-m\ge2$ and $n-\omega\ge3$.} In particular this covers every $n-m\ge3$.
	Relabel $[n]\setminus\Omega$ as $[n-\omega]$.
	\[
	\begin{aligned}
		&\underbrace{\Omega\subsetneq M'\subsetneq[n]}_{\substack{\forall M'\in\left(\mathcal F\setminus2^M\right):\\ \Omega\subsetneq M'\ \text{by Lemma~\ref{lem:upper-structure}(i)}}}
		\ \Longrightarrow\ M'=\Omega\sqcup\left(M'\setminus\Omega\right),\,
		|M'|=\omega+\left|M'\setminus\Omega\right| \Longrightarrow\ 1\le\left|M'\setminus\Omega\right|\le n-\omega-1 .
	\end{aligned}
	\]
	
	Put
	\[
	\ell_j
	=\sum_{\substack{M'\in\left(\mathcal F\setminus2^M\right)\\ |M'|=\omega+j}}
	\frac1{\binom{n-\omega}{j}}
	=\frac{\bigl|\{\,M'\in\left(\mathcal F\setminus2^M\right):|M'|=\omega+j\,\}\bigr|}{\binom{n-\omega}{j}}
	\quad(1\le j\le n-\omega-1),
	\]
	\[
	\alpha_j=\frac{\binom{n-\omega}{j}}{\binom n{\omega+j}}
	\quad(0\le j\le n-\omega-1).
	\]
	
	By Lemma~\ref{lem:upper-structure}(iii),
	\[
	\Phi\left(\mathcal F\setminus2^M\right)
	=\bigl\{\,M'\setminus\Omega:M'\in\left(\mathcal F\setminus2^M\right)\,\bigr\}
	\subsetneq2^{[n-\omega]},\qquad
	\varnothing,[n-\omega]\notin\Phi\left(\mathcal F\setminus2^M\right),
	\]
	\[
	M'_1\ne M'_2\in\left(\mathcal F\setminus2^M\right)
	\ \Longrightarrow\ \left(M'_1\setminus\Omega\right)\parallel\left(M'_2\setminus\Omega\right)
	\ \Longrightarrow\ \Phi\left(\mathcal F\setminus2^M\right)\ \text{is an antichain},
	\]
	\[
	\sum_{j=1}^{n-\omega-1}\ell_j
	=\sum_{j=1}^{n-\omega-1}\frac{\bigl|\{\,M'\in\left(\mathcal F\setminus2^M\right):|M'|=\omega+j\,\}\bigr|}{\binom{n-\omega}{j}}
	=\underbrace{\sum_{Y\in\Phi\left(\mathcal F\setminus2^M\right)}
		\frac1{\binom{n-\omega}{|Y|}}}_{\text{group by }|Y|=j}
	\ \underbrace{\le1}_{\eqref{LYM}} ,
	\]
	and Lemma~\ref{lem:upper-structure}(iv) gives
	\[
	\ell_{n-\omega-1}\le\frac{m-\omega}{n-\omega}.
	\]
	
	By Lemma~\ref{lem:alpha-monotone}, $\alpha_j$ is nondecreasing, with
	\[
	\alpha_{n-\omega-1}=\frac{n-\omega}{n},\qquad
	\alpha_{n-\omega-2}=\frac{(n-\omega)(n-\omega-1)}{n(n-1)}.
	\]
	\[
	\begin{aligned}
		&\lambda_n\left(\mathcal F\setminus2^M\right)
		=\sum_{M'\in\left(\mathcal F\setminus2^M\right)}\frac1{\binom n{|M'|}} =\underbrace{\sum_{j=1}^{n-\omega-1}
			\frac{\bigl|\{\,M'\in\left(\mathcal F\setminus2^M\right):|M'|=\omega+j\,\}\bigr|}{\binom n{\omega+j}}}
		_{\text{group by }|M'|=\omega+j,\ 1\le j\le n-\omega-1} \\[2pt]
		&=\sum_{j=1}^{n-\omega-1}
		\underbrace{\frac{\binom{n-\omega}{j}}{\binom n{\omega+j}}}_{=\alpha_j}
		\underbrace{\frac{\bigl|\{\,M'\in\left(\mathcal F\setminus2^M\right):|M'|=\omega+j\,\}\bigr|}{\binom{n-\omega}{j}}}_{=\ell_j}
		=\sum_{j=1}^{n-\omega-1}\alpha_j\ell_j \\[2pt]
		&=\alpha_{n-\omega-1}\ell_{n-\omega-1}
		+\sum_{j=1}^{n-\omega-2}\alpha_j\ell_j \le\alpha_{n-\omega-1}\ell_{n-\omega-1}
		+\underbrace{\alpha_{n-\omega-2}\!\sum_{j=1}^{n-\omega-2}\!\ell_j}_{\substack{\alpha_j\le\alpha_{n-\omega-2}\ (1\le j\le n-\omega-2)\\ \text{by Lemma~\ref{lem:alpha-monotone}}}} \\[2pt]
		&=\alpha_{n-\omega-2}\sum_{j=1}^{n-\omega-1}\ell_j
		+\bigl(\alpha_{n-\omega-1}-\alpha_{n-\omega-2}\bigr)\ell_{n-\omega-1} \le\underbrace{\alpha_{n-\omega-2}\cdot1}_{\sum_{j=1}^{n-\omega-1}\ell_j\le1}
		+\underbrace{\bigl(\alpha_{n-\omega-1}-\alpha_{n-\omega-2}\bigr)\frac{m-\omega}{n-\omega}}
		_{\substack{\ell_{n-\omega-1}\le\frac{m-\omega}{n-\omega}\\ \text{ by Lemma~\ref{lem:upper-structure}(iv)}}} \\[2pt]
		&=\frac{(n-\omega)(n-\omega-1)}{n(n-1)}
		+\underbrace{\left(\frac{n-\omega}{n}-\frac{(n-\omega)(n-\omega-1)}{n(n-1)}\right)\frac{m-\omega}{n-\omega}}
		_{=\frac{\omega(m-\omega)}{n(n-1)}} =\frac{m-\omega}{n}+\frac{(n-\omega-1)(n-m)}{n(n-1)} .
	\end{aligned}
	\]
			
	Adding the three blocks, with the bound established above for
	$n-m=1$, the direct computation for $n-\omega=2$, and the displayed
	bound in the remaining case $n-\omega\ge3$, gives \eqref{eq:f-omega1}
	for $\omega=1$ and \eqref{eq:f-omega2} for $\omega\ge2$.
	\end{proof}
	
\section{The Key Elementary Inequality}\label{sec:key-inequality}

\begin{lemma}[Threshold for $g_n$]\label{lem:g-threshold}
	For $n\ge 4$ and $0\le u\le n$,
	\[
	g_n(u)\le1+\frac{2}{n(n-1)}\iff n-u\le2 .
	\]
\end{lemma}
\begin{proof}
	Put
	\[h(j)=(n-1)j(j-1)-2(n-j+1)=(n-1)j^2+(3-n)j-2(n+1).\]
	Since $h(j+1)-h(j)=2(n-1)j+2>0$ for $j\ge0$, $h$ is strictly
	increasing on the nonnegative integers; moreover $h(2)=0$ and
	$h(3)=4n-2>0$ for $n\ge4$, hence
	$h(j)\le0\iff j\le2$ on this domain. From
	$g_n(u)=\frac un+\frac{n-u}{u+1}$,
	\[
	g_n(u)-1=\frac{u(u+1)+n(n-u)-n(u+1)}{n(u+1)}=\frac{(n-u)(n-u-1)}{n(u+1)} .
	\]
	Since $n(u+1)>0$ and $n(n-1)>0$, writing $j=n-u$ gives
	\[
	g_n(u)\le1+\frac{2}{n(n-1)}
	\iff (n-1)j(j-1)\le2(n-j+1)\iff h(j)\le0\iff j\le2 ,
	\]
	that is, $n-u\le2$.
\end{proof}

\begin{theorem}[Key elementary inequality]\label{thm:key-inequality}
	Let $n\ge4$, $1\le\omega\le m\le n-1$, $0\le s\le\omega$. Then
	\begin{equation}\label{eq:key-inequality}\tag{Ieq-key}
		\min\Bigl\{f_n(\omega,m,s),\ g_n(s)\Bigr\}\le1+\frac{2}{n(n-1)} .
	\end{equation}
\end{theorem}
\begin{proof}
	From $1\le\omega\le m\le n-1$ we get $1\le n-m\le n-\omega\le n-1$.
	
	\textbf{Case 1: $s\ge n-2$.} Then $n-s\le2$, so
	Lemma~\ref{lem:g-threshold} with $u=s$ gives
	$g_n(s)\le1+\frac{2}{n(n-1)}$, hence
	$\min\{f_n(\omega,m,s),g_n(s)\}\le g_n(s)\le1+\frac{2}{n(n-1)}$.
	
	\textbf{Case 2: $s\le n-3$.} We prove
	$f_n(\omega,m,s)\le1+\frac{2}{n(n-1)}$. Since $s\le\omega$ and
	$n-\omega\ge1$, $(n-\omega)(s-\omega)\le0$ throughout.
	
	\emph{Subcase $\omega=1$.}
	If $n-m=1$, then $\mathbf{1}_{n-m\ge2}=0$ and \eqref{eq:f-omega1} gives
	$f_n(1,n-1,s)=\frac1n+\frac1n+\frac{n-2}{n}=1<1+\frac{2}{n(n-1)}$.
	If $n-m\ge2$, subtracting $1$ from \eqref{eq:f-omega1} and multiplying
	by $n(n-1)$ gives, for $2\le n-m\le n-2$,
	\[
	n(n-1)\bigl(f_n(1,m,s)-1\bigr)
	=\underbrace{\frac{n(n-1)}{\binom{n}{n-m}}}_{\le\,2\ \text{by Lemma~\ref{lem:binom-est}(ii)}}-(n-m)
	\le2-2=0 ;
	\]
	for $n-m=n-1$ the two terms are both $n-1$, giving the same bound $0$.
	Hence $f_n(1,m,s)\le1<1+\frac{2}{n(n-1)}$.
	
	Now let $\omega\ge2$. Since indicators take values in $\{0,1\}$,
	\[
	2\cdot\mathbf{1}_{\omega\ge4}\mathbf{1}_{s\le\omega-2}\le2\quad(\omega\ge2).
	\]
	For $n-m\ge2$, subtracting $1$ from \eqref{eq:f-omega2} and simplifying
	over the common denominator $n(n-1)$ gives
	\begin{equation}\label{eq:f-minus-one}\tag{Eq-fn2-1}
		f_n(\omega,m,s)-1
		=\frac{(n-\omega)(s-\omega)+2\cdot\mathbf{1}_{\omega\ge4}\mathbf{1}_{s\le\omega-2}-(n-m)\omega}{n(n-1)}
		+\frac{\mathbf{1}_{\omega<m}}{\binom{n}{\omega}}+\frac1{\binom{n}{n-m}} .
	\end{equation}
	For $n-m=1$, the same computation with $\mathbf{1}_{n-m\ge2}=0$
	and $\frac1{\binom n{n-m}}=\frac1n$ gives
	\begin{equation}\label{eq:f-minus-one-sharp}\tag{Eq-fn2-2}
		f_n(\omega,n-1,s)-1
		=\frac{(n-\omega)(s-\omega)+2\cdot\mathbf{1}_{\omega\ge4}\mathbf{1}_{s\le\omega-2}}{n(n-1)}
		+\frac{\mathbf{1}_{\omega<n-1}}{\binom n\omega}.
	\end{equation}
	
	\emph{Subcase $n-m\ge2$.} Then $2\le n-m\le n-2$ and
	$2\le\omega\le m\le n-2$. Since $(n-\omega)(s-\omega)\le0$ and
	$2\cdot\mathbf{1}_{\omega\ge4}\mathbf{1}_{s\le\omega-2}-(n-m)\omega\le2-2\omega\le-2$ by
	the bound above, it follows from \eqref{eq:f-minus-one} that
	\[
	\begin{aligned}
		&f_n(\omega,m,s)-1\le\frac{-2}{n(n-1)}
		+\underbrace{\frac{2}{n(n-1)}}_{\substack{\frac{\mathbf{1}_{\omega<m}}{\binom n\omega}\le\frac{2}{n(n-1)}\\ \text{by Lemma~\ref{lem:binom-est}(ii)}}}
		+\underbrace{\frac{2}{n(n-1)}}_{\substack{\frac1{\binom n{n-m}}\le\frac{2}{n(n-1)}\\ \text{by Lemma~\ref{lem:binom-est}(ii)}}}
		=\frac{2}{n(n-1)} .
	\end{aligned}
	\]
	
	\emph{Subcase $n-m=1$.} Then $m=n-1$. By~\eqref{eq:f-minus-one-sharp},
	$f_n\le1+\frac{2}{n(n-1)}$ is equivalent to
	\begin{equation}\label{eq:aux-inequality}\tag{Ieq-equivalence}
		(n-\omega)(s-\omega)+2\cdot\mathbf{1}_{\omega\ge4}\mathbf{1}_{s\le\omega-2}
		+\frac{n(n-1)\mathbf{1}_{\omega<n-1}}{\binom{n}{\omega}}\le 2 .
	\end{equation}
	
	\textbf{(i) $2\le\omega\le n-3$.}
	Here $2\le\omega\le n-2$, so Lemma~\ref{lem:binom-est}(ii) gives
	$\frac{n(n-1)\mathbf{1}_{\omega<n-1}}{\binom{n}{\omega}}\le2$.
	If $s\ge\omega-1$, then $2\cdot\mathbf{1}_{\omega\ge4}\mathbf{1}_{s\le\omega-2}=0$ and
	$(n-\omega)(s-\omega)\le0$, so the left side of \eqref{eq:aux-inequality}
	is at most $2$. If $s\le\omega-2$, then $s-\omega\le-2$ gives
	$(n-\omega)(s-\omega)\le-2(n-\omega)\le-6$, and
	$2\cdot\mathbf{1}_{\omega\ge4}\mathbf{1}_{s\le\omega-2}\le2$ by the bound above; hence the
	left side is at most $-6+2+2=-2$. Thus \eqref{eq:aux-inequality} holds
	in (i).
	
	\textbf{(ii) $\omega\ge n-2$.}
	Then $\omega\in\{n-2,n-1\}$, and
	\begin{equation*}
		\frac{n(n-1)\mathbf{1}_{\omega<n-1}}{\binom{n}{\omega}}
		=\begin{cases}
			0, & \omega=n-1,\\[2pt]
			2, & \omega=n-2,
		\end{cases}
	\end{equation*}
	since $\mathbf{1}_{\omega<n-1}=0$ at $\omega=n-1$ and
	$\binom n{n-2}=\binom n2=\frac{n(n-1)}2$.
	From $s\le n-3$ and the bound above,
	$2\cdot\mathbf{1}_{\omega\ge4}\mathbf{1}_{s\le\omega-2}\le2$ in both cases, and
	\[
	\begin{aligned}
		\omega=n-1&:\quad (n-\omega)(s-\omega)\le-2,\quad \frac{n(n-1)\mathbf{1}_{\omega<n-1}}{\binom{n}{\omega}}=0 ;\\
		\omega=n-2&:\quad (n-\omega)(s-\omega)\le-2,\quad \frac{n(n-1)\mathbf{1}_{\omega<n-1}}{\binom{n}{\omega}}=2 .
	\end{aligned}
	\]
	The left side of \eqref{eq:aux-inequality} is therefore at most $0$ in
	the first case and at most $2$ in the second. Hence
	\eqref{eq:aux-inequality} holds in (ii).
	
	Thus $f_n(\omega,m,s)\le1+\frac{2}{n(n-1)}$ in Case 2; with Case 1 this
	proves \eqref{eq:key-inequality}.
\end{proof}

\emph{Remark.} The following tree records the case distinction used in the proof above.
\begin{center}
	\footnotesize
	\begin{tikzpicture}[
		grow=right,
		level 1/.style={level distance=20mm, sibling distance=16mm},
		level 2/.style={level distance=20mm, sibling distance=22mm},
		level 3/.style={level distance=20mm, sibling distance=12mm},
		level 4/.style={level distance=30mm, sibling distance=12mm},
		level 5/.style={level distance=28mm, sibling distance=6mm},
		edge from parent/.style={draw, thin}
		]
		\node {\eqref{eq:key-inequality}}
		child { node {$s\ge n-2$} }
		child { node {$s\le n-3$}
			child { node {$\omega=1$}
				child { node {$n-m=1$} }
				child { node {$n-m\ge2$}
					child { node {$n-m=n-1$} }
					child { node {$2\le n-m\le n-2$} }
				}
			}
			child { node {$\omega\ge2$}
				child { node {$n-m\ge2$} }
				child { node {$n-m=1$}
					child { node {$2\le\omega\le n-3$}
						child { node {$s\ge\omega-1$} }
						child { node {$s\le\omega-2$} }
					}
					child { node {$\omega\ge n-2$}
						child { node {$\omega= n-1$} }
						child { node {$\omega= n-2$} }
					}
				}
			}
		};
	\end{tikzpicture}
\end{center}

	\section{Proof of the Main Theorem}\label{sec:proof}
\begin{proof}[Proof of Theorem~\ref{thm:main}]
	We prove by strong induction on $n\ge4$ that every legal
	$\mathcal F\subsetneq2^{[n]}$ satisfies
	\[
	\lambda_n(\mathcal F)\le1+\frac{2}{n(n-1)} .
	\]

	\emph{Base case.} For $d=4$, Lemma~\ref{lem:lowdim-verified}
	gives the exact maximum $1+\frac{2}{d(d-1)}$, so the bound holds
	(with equality).

	\emph{Inductive step.} Let $n\ge5$ and assume that for every $4\le d\le n-1$ and every
	legal family in $2^{[d]}$,
	\[
	\lambda_d(\mathcal F)\le1+\frac{2}{d(d-1)} .
	\]
	Let $\mathcal F\subsetneq2^{[n]}$ be legal.

	If $\mathcal F$ is an antichain, \eqref{LYM} gives
	$\lambda_n(\mathcal F)\le1<1+\frac{2}{n(n-1)}$.

	Assume $\mathcal F$ is not an antichain. Fix $M\in\mathrm{Max}(\mathcal F)$ and take
	the parameters of Definition~\ref{def:params}. By Corollaries~\ref{cor:lower-nonempty}
	and~\ref{cor:S-in-Omega}, together with $\Omega\subseteq M$ and $M\ne[n]$,
	\[
	1\le\omega\le m\le n-1,\qquad 0\le s\le\omega .
	\]
	This is the parameter range of Theorems~\ref{thm:coupling-bound} and~\ref{thm:key-inequality}.

	The induction hypothesis gives \eqref{eq:induction};
	Theorem~\ref{thm:coupling-bound}
	therefore gives
	\[
	\lambda_n(\mathcal F)\le f_n(\omega,m,s).
	\]
	By Theorem~\ref{thm:global},
	\[
	\lambda_n(\mathcal F)\le g_n(s).
	\]
	Combining the two bounds with Theorem~\ref{thm:key-inequality},
	\[
	\lambda_n(\mathcal F)
	\le\min\left\{f_n(\omega,m,s),\,g_n(s)\right\}
	\le1+\frac{2}{n(n-1)} .
	\]
	This proves the inductive step and completes the strong induction.
	The extremal family $\mathcal I_n$ defined in \eqref{eq:extremal-family}
	shows that the bound is attained for every $n\ge4$.
\end{proof}

\section{Proof of the Poset Ramsey Number of
	\texorpdfstring{$(A\subsetneq B)\parallel C$}{(A ⊊ B) ∥ C}}\label{sec:ramsey}

\begin{proof}[Proof of Theorem~\ref{thm:ramsey}]
We first record that, for every $n$, $\varnothing$ and $[n]$ are
comparable with every element of $2^{[n]}$, so neither can occur in an
incomparable pair:
\begin{equation}\label{eq:no-endpoints}
	A\parallel C\ \Longrightarrow\ A,C\ne\varnothing\text{ and } A,C\ne[n],
	\qquad
	B\parallel C\ \Longrightarrow\ B,C\ne\varnothing\text{ and } B,C\ne[n] .
\end{equation}
Hence $(A\subsetneq B)\parallel C$ involves $A,B,C\notin\{\varnothing,[n]\}$.

\emph{Lower bound: $R_k\bigl((A\subsetneq B)\parallel C\bigr)\ge k+2$.}
Every layer $\binom{[k+1]}{i}$ of $2^{[k+1]}$ is an antichain. Color the
elements of $2^{[k+1]}$ by
\[
\chi(X)=
\begin{cases}
	1, & X=\varnothing,\\
	k, & X=[k+1],\\
	i, & |X|=i,\ 1\le i\le k,
\end{cases}
\]
This uses all $k$ colors. For $2\le i\le k-1$, color $i$ is the layer $\binom{[k+1]}{i}$, hence has no
2-chain $A\subsetneq B$ and so no $(A\subsetneq B)\parallel C$. Only
colors $1$ and $k$ remain. By \eqref{eq:no-endpoints}, a copy of
$(A\subsetneq B)\parallel C$ inside color $1$ or color $k$ would lie
entirely in $\binom{[k+1]}{1}$ or $\binom{[k+1]}{k}$, respectively. Both are layers, hence
antichains, so neither contains $(A\subsetneq B)\parallel C$. Thus this
$k$-coloring of $2^{[k+1]}$ has no monochromatic
$(A\subsetneq B)\parallel C$, and
$R_k\bigl((A\subsetneq B)\parallel C\bigr)\ge k+2$.
	
	\emph{Upper bound: $R_k\bigl((A\subsetneq B)\parallel C\bigr)\le k+2$.}
It suffices to prove that every $k$-coloring of $2^{[k+2]}$ contains a
monochromatic $(A\subsetneq B)\parallel C$: for every $n\ge k+2$,
$2^{[n]}$ contains $2^{[k+2]}$ as an induced subposet, so any $k$-coloring of $2^{[n]}$
restricts to one of $2^{[k+2]}$ and inherits the monochromatic copy.
	
	Suppose, for a contradiction, that some
	$\chi:2^{[k+2]}\to\{1,2,\dots,k\}$ has no monochromatic
	$(A\subsetneq B)\parallel C$. For $1\le i\le k$ let
	\[
	\mathcal F_i
	=\left\{\,X\in\left(2^{[k+2]}\setminus\{\varnothing,[k+2]\}\right):\chi(X)=i\,\right\}
	\]
	carry the order induced from $2^{[k+2]}$. Each $\mathcal F_i$ is legal in
	$2^{[k+2]}$: condition~(i) of Definition~\ref{def:legal} holds by
	construction, and condition~(ii) holds because a forbidden triple inside
	$\mathcal F_i$ would be a monochromatic $(A\subsetneq B)\parallel C$. Since $k+2\ge4$, Theorem~\ref{thm:main} applies to every $\mathcal F_i$
	and gives
	\[
	\lambda_{k+2}(\mathcal F_i)
	\le1+\frac{2}{(k+1)(k+2)} .
	\]
	The families $\mathcal F_1,\mathcal F_2,\dots,\mathcal F_k$ partition
	$2^{[k+2]}\setminus\{\varnothing,[k+2]\}$, whose Lubell function equals
	$k+1$ (each of its $k+1$ nonempty proper layers contributes exactly one
	unit). By \eqref{eq:additivity} applied to this disjoint union, the Lubell value
	of the whole family is the sum of the values on the blocks. Summing the $k$
	bounds above gives
\begin{equation}\label{eq:contradiction}\tag{Ieq-contradiction}
	k+1
	=\lambda_{k+2}\left(2^{[k+2]}\setminus\{\varnothing,[k+2]\}\right)
	=\sum_{i=1}^{k}\lambda_{k+2}(\mathcal F_i)
	\le k\Bigl(1+\frac{2}{(k+1)(k+2)}\Bigr)
	=k+\frac{2k}{(k+1)(k+2)},
\end{equation}
that is, $1\le \frac{2k}{(k+1)(k+2)}<1$, a contradiction. Hence every $k$-coloring of
$2^{[k+2]}$ contains a monochromatic $(A\subsetneq B)\parallel C$, and
$R_k\bigl((A\subsetneq B)\parallel C\bigr)\le k+2$.
	
	Together the two bounds give
	$R_k\bigl((A\subsetneq B)\parallel C\bigr)=k+2$.
\end{proof}
	
\emph{Remark.}
The same Lubell-function argument proves $R_k(\mathcal C_2)\le k$. Let $\chi:2^{[k]}\to\{1,2,\dots,k\}$ and put
$\mathcal F_i=\{X\subseteq[k]:\chi(X)=i\}$. If $\chi$ has no monochromatic
induced $\mathcal C_2$, every $\mathcal F_i$ is an antichain, so \eqref{LYM}
and \eqref{eq:additivity} yield
\[
k+1=\lambda_k\left(2^{[k]}\right)
=\sum_{i=1}^{k}\lambda_k(\mathcal F_i)\le k\cdot1=k ,
\]
a contradiction. The left side is $k+1$ because the $k+1$ layers of
$2^{[k]}$ contribute one unit each. Our upper bound has the same shape, as \eqref{eq:contradiction} shows, yet it
removes $[k+2]$ and $\varnothing$ from $2^{[k+2]}$.

The single criterion is the induced condition of the target poset, namely
whether $\varnothing$ or $[n]$ can occur in the copy we seek. Both are
comparable with every element of $2^{[n]}$, whereas
$(A\subsetneq B)\parallel C$ requires one member incomparable with the
other two. Hence $\varnothing$ and $[n]$ cannot occur and deleting them
loses nothing. For $\mathcal C_2$ one inclusion suffices, so $\varnothing$
and $[n]$ can occur and must be counted. When a Lubell-function bound is
used to prove an upper bound on a poset Ramsey number, one must always
check whether $\varnothing$ or $[n]$ can occur in the copy we seek. If
they can, $[n]$ and $\varnothing$ must not be discarded.

\appendix
\section{Verification of the low-dimensional maxima}\label{app:lowdim}
\begin{lemma}[Low-dimensional maxima]\label{lem:lowdim-verified}
The four maxima are as follows.
\begin{table}[htbp]
	\centering
	\renewcommand{\arraystretch}{1.6}
	\refstepcounter{table}\label{tab:lowdim}
	\begin{tabular}{|c|c|c|c|c|}
		\hline
		$n$ & $1$ & $2$ & $3$ & $4$ \\
		\hline
		$ \max_{\text{\rm legal }\mathcal F\subsetneq2^{[n]}}\lambda_n(\mathcal F)$ & $0$ & $1$ & $1$ & $\frac76$ \\
		\hline
	\end{tabular}
\end{table}

One legal family attaining each maximum is
\[
\begin{aligned}
	n=1:\ & \mathcal F=\varnothing,\\
	n=2:\ & \mathcal F=\{\{1\},\{2\}\},\\
	n=3:\ & \mathcal F=\{\{1\},\{2\},\{3\}\},\\
	n=4:\ & \mathcal F=\{\{1\},\{2\},\{1,2\},\{1,2,3\},\{1,2,4\}\}.
\end{aligned}
\]
For $n=4$ this family is exactly $\mathcal I_4$ from \eqref{eq:extremal-family}.
\end{lemma}

For $n=1$, $2^{[1]}\setminus\{[1],\varnothing\}=\varnothing$,
so $\mathcal F=\varnothing$ and $\lambda_1(\mathcal F)=0$. For $n=2$,
$2^{[2]}\setminus\{[2],\varnothing\}=\{\{1\},\{2\}\}$; the two members
have weight $1/\binom21=1/2$ and are incomparable, so the largest value
is $1$, attained only by $\mathcal F=\{\{1\},\{2\}\}$.
For $n=3$, $2^{[3]}\setminus\{[3],\varnothing\}=\{\{1\},\{2\},\{3\},\{1,2\},\{1,3\},\{2,3\}\},$
and every member has weight $1/3$, so
$\lambda_3(\mathcal F)=|\mathcal F|/3$. Write a forbidden triple as $(A,B,C)$, so that $A\subsetneq B$,
$A\parallel C$ and $B\parallel C$. The following list gives all
fifteen four-member families and, for each of them, one forbidden
triple contained in it:
\[
\begin{array}{l|l}
	\multicolumn{1}{c|}{\mathcal F} & \multicolumn{1}{c}{(A,B,C)}\\
	\hline
	\{\{1\},\{2\},\{1,2\},\{3\}\} & (\{1\},\{1,2\},\{3\})\\
	\{\{1\},\{2\},\{1,2\},\{1,3\}\} & (\{1\},\{1,3\},\{2\})\\
	\{\{1\},\{2\},\{1,2\},\{2,3\}\} & (\{1\},\{1,2\},\{2,3\})\\
	\{\{1\},\{2\},\{3\},\{1,3\}\} & (\{1\},\{1,3\},\{2\})\\
	\{\{1\},\{2\},\{3\},\{2,3\}\} & (\{2\},\{2,3\},\{1\})\\
	\{\{1\},\{2\},\{1,3\},\{2,3\}\} & (\{1\},\{1,3\},\{2\})\\
	\{\{1\},\{1,2\},\{3\},\{1,3\}\} & (\{1\},\{1,2\},\{3\})\\
	\{\{1\},\{1,2\},\{3\},\{2,3\}\} & (\{1\},\{1,2\},\{3\})\\
	\{\{1\},\{1,2\},\{1,3\},\{2,3\}\} & (\{1\},\{1,2\},\{2,3\})\\
	\{\{1\},\{3\},\{1,3\},\{2,3\}\} & (\{1\},\{1,3\},\{2,3\})\\
	\{\{2\},\{1,2\},\{3\},\{1,3\}\} & (\{2\},\{1,2\},\{3\})\\
	\{\{2\},\{1,2\},\{3\},\{2,3\}\} & (\{2\},\{1,2\},\{3\})\\
	\{\{2\},\{1,2\},\{1,3\},\{2,3\}\} & (\{2\},\{1,2\},\{1,3\})\\
	\{\{2\},\{3\},\{1,3\},\{2,3\}\} & (\{2\},\{2,3\},\{1,3\})\\
	\{\{1,2\},\{3\},\{1,3\},\{2,3\}\} & (\{3\},\{1,3\},\{1,2\})\\
\end{array}
\]
A family with more than four members contains one of these
four-member families, hence contains a forbidden triple as well.
Therefore a legal family has $|\mathcal F|\le3$, so
$\lambda_3(\mathcal F)=|\mathcal F|/3\le1$; equality is attained.

For $n=4$ we use a naive exhaustive search. By
Definition~\ref{def:legal}(i) the candidates are the $14$ members of
$U=2^{[4]}\setminus\{\varnothing,[4]\}$, so there are
$2^{14}=16384$ families $\mathcal F\subseteq U$; we test
condition~(ii) of Definition~\ref{def:legal} on each of them and
maximize $\lambda_4(\mathcal F)$ over the legal ones. Put
\[
w(X)=\frac{12}{\binom4{|X|}}\in\{2,3\},\qquad
\lambda_4(\mathcal F)=\frac1{12}\sum_{X\in\mathcal F}w(X),
\qquad
\lambda_4(\mathcal F)>\frac76\ \Longleftrightarrow\ \sum_{X\in\mathcal F}w(X)>14 .
\]

\begin{algorithm}[htbp]
	\caption{Naive exhaustive search for $n=4$}\label{alg:n4}
	\begin{algorithmic}[1]
		\Require $U=2^{[4]}\setminus\{\varnothing,[4]\}$
		\Ensure $\max_{\text{legal }\mathcal F\subseteq U}\lambda_4(\mathcal F)$ and one legal family attaining it
		\State $\mathit{best}\gets 0$; $\mathcal F_{\mathrm{best}}\gets\varnothing$
		\For{each $\mathcal F\subseteq U$} \Comment{$2^{14}=16384$ families}
		\State $\mathit{ok}\gets\mathtt{true}$
		\For{each pair $A\subsetneq B$ in $\mathcal F$}
		\If{some $C\in\mathcal F$ has $C\parallel A$ and $C\parallel B$}
		\State $\mathit{ok}\gets\mathtt{false}$; \textbf{break}
		\EndIf
		\EndFor
		\If{$\mathit{ok}$} \Comment{Definition~\ref{def:legal}(ii) holds}
		\State $w\gets\sum_{X\in\mathcal F}\dfrac{12}{\binom4{|X|}}$
		\If{$w>\mathit{best}$}
		\State $\mathit{best}\gets w$; $\mathcal F_{\mathrm{best}}\gets\mathcal F$
		\EndIf
		\EndIf
		\EndFor
		\State \Return $(\mathit{best}/12,\ \mathcal F_{\mathrm{best}})$ \Comment{$\mathit{best}/12=7/6$}
	\end{algorithmic}
\end{algorithm}

The search returns $\mathit{best}=14$, hence the maximum is $\frac76$. The Python code follows.
\begin{lstlisting}[style=python]
from fractions import Fraction

# Subsets of [4] are integers 0..15: bit i-1 stands for element i.
U = list(range(1, 15))              # 2^[4] \ {empty, [4]}: 14 members
C4 = (1, 4, 6, 4, 1)               # binomial(4,k)
W = [0] * 16                        # w(X) = 12/binomial(4,|X|)
for X in range(1, 15):
	W[X] = 12 // C4[X.bit_count()]
	
def sub(P, Q):                      # P subsetneq Q
	return P != Q and (P & ~Q) == 0

def par(P, Q):                      # P parallel Q (incomparable)
	return (P & ~Q) != 0 and (Q & ~P) != 0
	
def legal(F):                       # Definition (ii)
	for P in F:
		for Q in F:
			if not sub(P, Q):
				continue
			for C in F:             # forbidden triple (P,Q,C)
				if par(C, P) and par(C, Q):
					return False
	return True
	
def show(X):                        # binary code back to set notation
	return '{' + ','.join(str(i + 1) for i in range(4) if X >> i & 1) + '}'
	
best, witness = 0, None
for mask in range(1 << len(U)):     # 2^14 = 16384 families
	F = [U[i] for i in range(len(U)) if mask >> i & 1]
	if legal(F):
		w = sum(W[X] for X in F)
		if w > best:
			best, witness = w, F
	
print(Fraction(best, 12))          # 7/6
print([show(X) for X in witness])  # one maximizer
\end{lstlisting}

\end{document}